\documentclass[10 pt]{article}
\let\PolishStrokeL\l
\usepackage[header, margin]{classic}
\usepackage{float}
\usetikzlibrary{automata,arrows,positioning,calc}
\usepackage{amsrefs}

\usepackage{bm}
\usepackage{xcolor}

\begin{document} 

\title{Universality of the Mehta-Pandey ensembles} 

\vspace{1cm}
\noindent

\begin{minipage}[b]{0.16\textwidth}
\hspace{1cm} 
 \end{minipage}
 \begin{minipage}[b]{0.3\textwidth}
 \author{Benjamin Eisley}

\address{Courant Institute, \\
		New York University \\
bpe9656@nyu.edu}
 \end{minipage}
 \begin{minipage}[b]{0.3\textwidth}
 \author{Albert Zhang}

\address{Courant Institute, \\
		New York University \\
acz271@nyu.edu}
 \end{minipage}
\begin{minipage}[b]{0.3\textwidth}
 \end{minipage}

\begin{abstract}
		We establish universality for the Mehta-Pandey ensembles $\WOE + a \, N^{-\half} \WUE$ and $\WOE + a \, N^{-1/6} \WUE$, which interpolate between the generalized Wigner orthogonal ensemble ($\WOE$) and the Wigner unitary ensemble ($\WUE$) in the bulk and at the edge of the spectrum, respectively.
      In particular, we show fixed gap universality in the bulk of the first ensemble, and universality of fluctuations at the edge for the second.

      The eigenvalue dynamics of the Dyson Brownian motion induced by a Gaussian Mehta-Pandey ensemble do not decouple from the eigenvector flow.
      When implementing the three-step strategy \`a la Erd\H os and Yau \cite{ErYa15}, the lack of decoupling prevents direct analysis of the local relaxation of eigengap statistics.
      We overcome this difficulty by developing a variant of the strategy that combines Bourgade's quantitative coupling \cite{Bo22} with a two-moment matching theorem.
\end{abstract}

\tableofcontents


\section{Introduction}%
\label{sec:Introduction}

\subsection{Universality in random matrix theory}\label{sec: Universality}

The study of random matrices has a long history by now, originating in Wigner's surmise that the spectral distributions of large random matrices model the spectra of large quantum systems \cite{Wi55}.
The Wigner-Dyson-Gaudin-Mehta (universality) conjecture asserts that eigengap distributions are universal up to symmetry class.
The dynamical approach developed by Erd\H os, Yau, and collaborators, paired with Green function perturbation arguments such as the 4-moment matching of Tao and Vu \cite{TaVu11}, has resolved many of the questions pertaining to universality; we refer to the introduction of \cite{ErYa15} for a survey of the works involved.
The key idea is to consider the reversible (matrix) Langevin dynamics associated to the Gaussian $\b$-ensemble:
\begin{equation}\label{intro:dH}
		dH_t = \frac{1}{\sqrt{N}} \, dB_t - \frac{1}{2} \, H_t \, dt,
\end{equation}
where the matrix Brownian motion $(B_t)_{t \geq 0}$ is defined casewise in $\b = 1, 2$ (see section \ref{sec:Dynamical invariance}).
Analyzing the associated autonomous system of SDEs for the eigenvalues (known as Dyson Brownian motion):
\begin{equation}\label{intro:dla}
		d\la_k = \sqrt{ \frac{2}{\b N}} d\tilde B_k + \l( - \frac{1}{2} \la_k + \frac{1}{N} \sum_{\ell \neq k} \frac{1}{\la_k - \la_\ell} \r) dt,
\end{equation}
generally enables one to establish universality of Gaussian divisible ensembles, i.e. Wigner matrices whose entries have a small Gaussian component. Then, perturbative arguments such as moment matching \cites{TaVu11, KnYi13, Zh26}, reverse heat flow \cites{EPRSY10,Bo22}, or invariance along matrix dynamics \cites{BoYa17, LeS15} may be used to remove the Gaussian component, establishing universality for a fairly broad class of ensembles.

\subsection{The Mehta-Pandey Ensembles}\label{sec: Mehta Pandey}

In this paper, we consider universality at the phase transition between two symmetry classes, studying in particular the \emph{(Gaussian) Mehta-Pandey (bulk and edge) ensembles}:
\begin{align}
	\GMP_b(a) &:= \GOE \, + \, a \, N^{-1/2} \, \GUE, \label{eq: GMP bulk} \\ 
    \GMP_e(a) &:= \GOE \, + \, a \, N^{-1/6} \, \GUE, \label{eq: GMP edge}
\end{align}
where $a > 0$ is independent of $N$ and the $\GOE$ and $\GUE$ are sampled independently.
The bulk statistics of $\GMP_b$ and the edge statistics of $\GMP_e$ differ from and interpolate between those of a $\GOE$ and $\GUE$.

According to Dyson's threefold way, the $\GOE$ and $\GUE$ model the Hamiltonians of time-reversible and irreversible chaotic quantum systems, respectively \cite{DF61}.
The Mehta-Pandey bulk ensemble is used as a model for weakly irreversible chaotic quantum systems; this choice has been empirically justified for at least one such system \cite{DEtAl09}.
By fitting experimental data to the spectra of Mehta-Pandey bulk ensembles, physicists have estimated the time-invariant components of various quantum phenomena \cite{WRB67}.

Mehta-Pandey edge statistics appear inside the half-space Airy line ensemble $\calA^{\t{hs}; \varpi}$, a model of last passage percolation \cites{BaBaCS, DimSY, DimY}. 
The half-space Airy line ensemble is a one-parameter family ($-\infty < \varpi \leq \infty$) of infinite line ensembles on $[0, \infty)$.
The law of $\calA^{\t{hs}; 0}(t)$ is given by sampling the Airy $1$ point process (the edge statistics of a $\GOE$) then running non-intersecting Brownian motion (Dyson Brownian motion with $\b = 2$) for time $N^{-1/3} \, t$; this gives the edge statistics of $\GOE + t^{1/2} \, N^{-1/6} \GUE$.
Similarly, the law of $\calA^{\t{hs}; \infty}$ is given by sampling the Airy $4$ point process, doubling each particle, then running non-intersecting Brownian motion; this gives the edge statistics of $\GSE + t^{1/2} \, N^{-1/6} \, \GUE$, for which universality can be established using the techniques of our paper (see remark \ref{rmk: GSE}).

Mehta and Pandey \cite{MePa83} were the first to derive the $d$-point correlation functions of the bulk ensemble.
They found that for $E \in (-2, 2)$ the $d$-point correlation function $R_d$ (definition \ref{def: correlation function} below) of the ordered eigenvalues of $\GMP_b(a)$ satisfies:
\begin{equation}
    \rho^{-d} \, R_d\rnd{E+\frac{x_1}{N\rho}, ..., E+\frac{x_d}{N\rho}}
    = \det\rnd{\mathbf{M}_E}^{1/2} + o(1),
\end{equation}
where $\rho = \rho_{\t{sc}}(E)$ is the density of the semicircle law at $E$ (defined later in this section) and $\mathbf{M}_E$ is the $2d$ by $2d$ matrix:
\begin{equation}
    \mathbf{M}_E =
    \begin{bmatrix}
        \t{sinc}\rnd{x_j-x_k} & D_E(x_j-x_k) \\
        J_E(x_j - x_k) & \t{sinc}\rnd{x_j-x_k}
    \end{bmatrix}_{j, k = 1}^d
\end{equation}
with:
\begin{align}
    D_E(r) &= -\frac{1}{\pi} \int_0^\pi u \, \sin\rnd{ru} \, \exp\rnd{a^2\rho^2u^2} \, du, \\
    J_E(r) &= -\frac{1}{\pi} \int_\pi^\infty u^\inv \, \sin\rnd{ru} \, \exp\rnd{-a^2\rho^2u^2} \, du, \\
    \t{sinc}(x) &= \sin(\pi x)/(\pi x).
\end{align}

Forrester, Nagao, and Honner derived the analogous scaling limit for $d$-point correlation functions of $\GMP_e(a)$ at the spectral edge \cite{FoNH99}.

Mathematical analysis of the Mehta-Pandey ensembles has generally been limited to the Gaussian case (see remark \ref{rmk: notable exception} for one notable exception).
This restriction is present in the work of Mehta-Pandey and Forrester-Nagao-Honner, and also in recent work such as \cite{C26}, which identified a continuous phase transition in the fluctuations of the eigenvalue counting function in the bulk of the subcritical Gaussian Mehta-Pandey ensemble $\GOE + aN^{-c}\GUE$ over $0< c < 1/2$.
Our work shows how to overcome limitations of this type.

We prove that the eigengaps in the bulk of $\GMP_b$ and the eigenvalues at the edge of $\GMP_e$ are universal: they exhibit the same statistics when the $\GOE$ and $\GUE$ are replaced by their Wigner counterparts.\footnote{Fixed gap universality does not imply universality of the $d$-point statistics at fixed $E \in (-2, 2)$ (fixed energy universality).
However, fixed gap universality generally implies universality of the $d$-point statistics after averaging over $E$ in any mesoscopic energy window (averaged energy universality), see for instance \cite{ErYa17}*{Lemma 14.8}.}
Naively adapting the dynamical approach described in section \ref{sec: Universality} runs into the following issue.
To derive Dyson Brownian motion, one first combines It\^o's formula and equation \ref{intro:dH} to obtain:
\begin{equation} \label{eq: general eigenvalue flow}
    d\la_k = \frac{1}{\sqrt{N}} \, u_k^* dB_t u_k - \half \, \la_k \, dt + \frac{1}{N} \sum_{\ell \neq k} \frac{1}{\la_k-\la_\ell} \, \rnd{u_k^* dB_t u_\ell} \, \rnd{u_\ell^* dB_t u_k}.
\end{equation}
For $\b = 1$, the eigenvectors $u_k$ of $H$ are real and the noise $B_t$ is invariant under orthogonal conjugation, so we may replace $u_k^* dB u_\ell$ with $dB_{k, \ell}$ without changing the statistics of the eigenvalue flow.
For $\b = 2$, the noise is invariant under unitary conjugation, so again equation \ref{intro:dla} follows.
On the other hand, if the noise is induced by a Mehta-Pandey ensemble ($B_t - B_s \overset{(d)}{=} \rnd{t-s}^{1/2} \, \GMP(a)$), then the eigenvectors of $H$ are complex but the noise is only invariant under orthogonal conjugation, so Dyson Brownian motion does not decouple from the eigenvector flow.

Before we state our main results, let us consider why (\ref{eq: GMP bulk}) and (\ref{eq: GMP edge}) are the natural crossover ensembles, as opposed to $\GUE + a \, N^{-1/2} \, \GOE$ (in the bulk) and $\GUE + a \, N^{-1/6} \, \GOE$ (at the edge).
Notice (\ref{eq: GMP bulk}) and (\ref{eq: GMP edge}) can be obtained by running $\b = 2$ Dyson Brownian motion starting from a $\GOE$ initial condition.
Since the noise is invariant under unitary conjugation, (\ref{eq: general eigenvalue flow}) decouples from the eigenvector flow.
On the other hand, to obtain  $\GUE + a \, N^{-1/2} \, \GOE$ or $\GUE + a \, N^{-1/6} \, \GOE$, it is natural to run $\b = 1$ Dyson Brownian motion starting from a $\GUE$ initial condition.
Since the eigenvectors of the $\GUE$ are complex and the noise is only invariant under orthogonal conjugation, (\ref{eq: general eigenvalue flow}) does not decouple from the eigenvector flow.
If we abandon this approach, and instead generate $\GUE + a \, N^{-1/2} \, \GOE$ or $\GUE + a \, N^{-1/6} \, \GOE$ as we did for (\ref{eq: GMP bulk}) and (\ref{eq: GMP edge}), we must run $\b = 2$ Dyson Brownian motion for time $t \gg 1$.
It follows by the logic described in section \ref{sec: Universality} (see e.g. \cite{ErYa17}) that the local statistics of $\GUE + a \, N^{-1/2} \, \GOE$ and $\GUE + a \, N^{-1/6} \, \GOE$ are indistinguishable from those of a $\GUE$.
Thus (\ref{eq: GMP bulk}) and (\ref{eq: GMP edge}) are the natural crossover ensembles, as claimed.

\subsection{Main Results}\label{sec: main results}
Our main result is universality of the \emph{(Wigner) Mehta-Pandey (bulk and edge) ensembles (with matched imaginary variance)}:
\begin{align}
	\WMP_b(a) &:= \WOE \, + \, a \, N^{-1/2} \, \WUE^* \\
    \WMP_e(a) &:= \WOE \, + \, a \, N^{-1/6} \, \WUE^*
\end{align}
where $\WOE$ and $\WUE^*$ are independent Wigner orthogonal and matched unitary ensembles (see section \ref{sub:Notations}).
For $1 \leq i \leq N$, we let:
\begin{equation}
    \kappa(i) = \min\crl{i, N+1-i}, \hspace{0.5cm} \vsg(i) = \kappa(i)^{1/3} \, N^{2/3}.
\end{equation}
Note that (by theorem \ref{thm: evalue rigidity} below) the eigenvalues of a generalized Wigner ensemble fluctuate on a scale slightly larger than $\vsg(i)^\inv$.
We say that $i$ lives in the bulk if there exists some $\a > 0$ independent of $N$ such that $i \in [\![\a N, (1-\a) N]\!]$, and we say that $i$ is at the edge if $\kappa(i) \leq N^\ee$, where $\ee > 0$ is a small constant independent of $N$ used throughout this paper.
Let $\gamma_i$ denote the $i$-th typical location of the semicircle, as defined in section \ref{sub:Notations}, and let $\sg^2 = 1+a^2 N^{-1/3}$ denote the scale of the support of $\WMP_e(a)$.
Given a random matrix $S$ with eigenvalues $\la_1^S \leq \cdots \leq \la_N^S$, we call $\calG_i^S$ the $i$-th eigengap of $S$ and:
\begin{equation}
    \hat\la_i^S = \vsg(i) \, \rnd{\la_i^S-\sg \, \gamma_i}, \hspace{0.5cm} \hat\calG_i^S = \vsg(i) \, \calG_i,
\end{equation}
the $i$-th normalized eigenvalue and eigengap, respectively.\footnote{The normalization $\hat \la_i = \vsg(i) \, \rnd{\la_i^S-\sg \, \gamma_i}$ is adapted to the edge ensemble.
One could define the corresponding normalization for the bulk ensemble, but we do not need it in this work.}
Given $\bs{i} = (i_1, ..., i_d)$, we let $\hat\la_{\bs{i}} = (\hat\la_{i_1}^S, ..., \hat\la_{i_d}^S)$ and $\hat\calG_{\bs{i}}(S) = (\hat \calG_{i_1}^S, ..., \hat \calG_{i_d}^S)$.
Our contribution is as follows:

\begin{theorem}[Gap universality] \label{thm: gap comparison}
	Let $F \colon \R^d \rightarrow \R$ be supported on $B_L(0)$ with $\pp_1 \cdots \pp_d \, F \in C^1$.
    Then there exists a constant $C = C_{L, d, F}$ dependent on $L$, $d$ and $\norm{\pp_1 \cdots \pp_d \, F}_{C^1}$ so that for $\ee > 0$ and $N \geq N_0(\ee)$, for $\bs{i} \in [\![1, N-1]\!]^d$ in the bulk:
    \begin{equation}
        \abs{\EE\sq{F\rnd{\hat\calG_{\bs{i}}\rnd{\WMP_b(a)}} - F\rnd{\hat\calG_{\bs{i}}\rnd{\GMP_b(a)}}}}
        \leq C \, N^{\ee-1/22}.
    \end{equation}
\end{theorem}

\begin{theorem}[Edge universality] \label{thm: edge comparison}
	Let $F$, $C$, $\ee$, and $N$ be as in theorem \ref{thm: gap comparison}.
    Then for $\bs{i}$ at the edge:
    \begin{equation}
        \abs{\EE\sq{F\rnd{\hat\la_{\bs{i}}\rnd{\WMP_e(a)}} - F\rnd{\hat\la_{\bs{i}}\rnd{\GMP_e(a)}}}}
        \leq C \, N^{\ee-1/6}.
    \end{equation}
\end{theorem}

Our proof proceeds in three steps (see sections \ref{sec:Dynamical invariance}, \ref{sec:Moment matching}, and \ref{sec:remove-gde}, respectively).
First, we run time-concatenated dynamics, so that in terms of local gap statistics:
\begin{equation}\label{intro:step1}
	\GOE + \sqrt{s} \, \GUE \approx \GDE_{t_0} + \sqrt{s} \, \GUE,
\end{equation}
where the $\GDE_{t_0}$ is independent of the $\GUE$, and approximates the $\WOE$ in a manner which we will make precise in definition \ref{def: gaussian divisible approximation}.
In particular, we run $\b = 1$ Dyson Brownian motion up to time $t_0 \in (\varphi^C/N, 1]$ (where $\varphi^C$ is a subpolynomial error parameter defined later in this section) to couple the $\GOE$ and $\GDE_{t_0}$, and apply homogenization estimates from \cite{Bo22} to guarantee that the resulting eigengaps must be close, then run $\b = 2$ Dyson Brownian motion up to time $s = O(N^{-1})$ (for the bulk ensemble) or $O(N^{-1/3})$ (for the edge), and prove that the eigengaps remain similar along the flow (notably, out of equilibrium), to obtain (\ref{intro:step1}).
We then apply a $2$-moment matching argument to replace the $\GUE$ with a $\WUE^*$ so that:
\begin{equation}\label{intro:step2}
	\GDE_{t_0} \, + \sqrt{s} \, \GUE \approx \GDE_{t_0} \, + \, \sqrt{s} \, \WUE^*.
\end{equation}
Two moments suffice because of the leading factor in front of the $\GUE$; while $s = O(N^{-1})$ is necessary in the bulk, $s = O(N^{-1/3})$ suffices at the edge because the eigenvalue fluctuation scale is much larger, allowing us to analyze the Green's function farther from the real axis and so reduce noise in our Lindeberg swap.
Finally, we apply moment matching to get rid of the Gaussian component in $\GDE_{t_0}$, so that:
\begin{equation}\label{intro:step3}
		\GDE_{t_0} + \sqrt{s} \, \WUE^* \approx \WOE + \sqrt{s} \, \WUE^*,
\end{equation}
as claimed.

\begin{remark}\label{rmk: notable exception}
    In \cite{FelSo10}, Feldheim and Sodin established universality of the $d$-point correlation measures at the edge of $\WMP_e(a)$ in the special case where the entries of $\WMP_e(a)$ have symmetric distributions.
    Our approach applies to a more general class of Wigner Mehta-Pandey edge ensembles, as it does not require Feldheim and Sodin's symmetry condition.
\end{remark}

\begin{remark}
    An approach to microscopic universality based on loop equations was recently developed by Bourgade and Huang \cite{BoHu26}, but in the case of the Mehta-Pandey ensembles there is no hierarchy of closed equations for the Stieltjes transform.
    In particular, the Mehta-Pandey bulk ensemble (resp. edge ensemble) with parameter $a$ does not correspond to a $\t{Sine}_\beta$ ensemble (resp. $\t{Airy}_\beta$ ensemble) with parameter $\b=\b(a) \in [1, 2]$.
\end{remark}

\begin{remark}
    Our techniques can be adapted to establish gap and averaged $d$-point universality for the joint distribution of the eigenvalues of the multi-time models:
    \begin{align}
        \rnd{\sum_{i=1}^n \WOE_i + N^{-1/2} \, \sum_{j=1}^m a_j \WUE^*_j}_{n, m \in \N} &\hspace{0.25cm} \t{(in the bulk)}, \\
        \rnd{\sum_{i=1}^n \WOE_i + N^{-1/6} \, \sum_{j=1}^m a_j \WUE^*_j}_{n, m \in \N} &\hspace{0.25cm} \t{(at the edge)},
    \end{align}
    for $\rnd{\WOE_i}_{i \in \N}$ and $\rnd{\WUE^*_j}_{j \in \N}$ mutually independent Wigner orthogonal and matched Wigner unitary ensembles (respectively), and $\rnd{a_j}_{j \in \N}$ a sequence of positive real numbers.
    The proof is a bookkeeping exercise - we omit it to streamline the presentation of our main result.
\end{remark}

\begin{remark}\label{rmk: GSE}
    Mehta and Pandey also considered the interpolation $\t{GSE} + a \, N^{-1/2} \, \GUE$ between the Gaussian symplectic and Gaussian unitary ensembles, which corresponds to a weakly irreversible chaotic quantum system with odd spin.
    The results and techniques in our paper should extend to this model and the corresponding edge ensemble without issue, but we focus on the $\GOE$ - $\GUE$ interpolation to ease notation and technical details.
\end{remark}

\subsection{Notation}%
\label{sub:Notations}

In this paper we denote by $c, C > 0$ generic small and large constants independent of $N$ whose exact values may vary from line to line.
We denote by:
\begin{equation}
		\vphi = e^{C_0 (\log \log N)^2}
\end{equation}
a subpolynomial error parameter, with $C_0 > 0$ large enough that the results in \cite{Bo22} hold.
Our results depend on a small error parameter $\ee > 0$, and hold only for $N \geq N_0(\ee)$.
To ease notation, we absorb all constant factors into $\ee$, so the exact value of $N_0$ may vary from line to line.

We suppress subscripts, superscripts, and function parameters whenever they are clear from context.
Given a vector $\bs{u} \in \R^d$ and a function $f \colon \R \to \R$, we denote by $f(\bs{u})$ the vector whose $j$-th component is $f(\bs{u})_j = f(u_j)$.
Similarly, division of vectors and inequality between vectors are understood entrywise: $\rnd{\bs{u} / \bs{v}}_j = u_j/v_j$, and $\bs{u} \leq \bs{v}$ if and only if $u_j \leq v_j$ for $j = 1, ..., d$.

Ensembles with different names are independent and ensembles with the same name are identical unless otherwise stated.
(Ensembles expressed as the sum of two simpler ensembles, e.g. $\GOE + a N^{-1/2}\GUE$, ignore this rule.)
Given a (random) matrix $S$ and $z \in \C$, we call $G = G^S(z) = (S - z)^\inv$ the Green's function of $S$ at $z$.
We call a symmetric random matrix $G$ a Gaussian orthogonal ensemble ($\GOE$) if $G_{i, j}$ ($i < j$) and $G_{i, i} / \sqrt{2}$ are mutually independent centered Gaussians of variance $1/(N+1)$.
We call a self-adjoint random matrix a Gaussian unitary ensemble ($\GUE$) if $\Re G_{i, j}$, $\Im G_{i, j}$ ($i < j$), and $G_{i, i} / \sqrt{2}$ are mutually independent centered Gaussians of variance $1/2N$.
We define the Wigner ensembles as follows:

\begin{definition}[$\WOE$/$\WUE$]
    Let $S$ be a self-adjoint random matrix whose upper triangular entries are centered and mutually independent.
    Suppose there exist constants $c, C_p > 0$ independent of $N$ such that for $i \leq j$ and $p \geq 0$:
    \begin{equation}\label{eq: var scaling}
        \EE\sq{\abs{S_{i, j}}^2} \geq cN^\inv,
    \end{equation}
    and:
	\begin{equation}\label{eq: var-p scaling}
        \EE\sq{\abs{S_{i, j}}^p} \leq C_p N^{-p/2}.
    \end{equation}
    Suppose furthermore that:
	\begin{equation}\label{eq: doubly-stoch}
        \sum_{i=1}^N \EE\sq{\abs{S_{i, j}}^2} = 1.
    \end{equation}
	Then we call $S$ a generalized Wigner ensemble ($\WE$). 
    If the entries of $S$ are real, we call $S$ a Wigner orthogonal ensemble ($\WOE$).
    If instead the entries of $S$ are complex, and if centering, mutual independence, (\ref{eq: var scaling}), and (\ref{eq: var-p scaling}) hold for $\Re S_{ij}$, $\Im S_{ij}$ ($i < j$), and $S_{ii}$, then we call $S$ a Wigner unitary ensemble ($\WUE$).
    In this case, if we also have that $\Re S_{ij}$, $\Im S_{ij}$ ($i < j$), and $S_{ii}/\sqrt{2}$ have variance $1/2N$ (as for the $\GUE$), we call $S$ a matched Wigner unitary ensemble ($\WUE^*$).
\end{definition}

A (real) Gaussian divisible ensemble\footnote{Complex Gaussian divisible ensembles are defined similarly, but we do not need them in this work.} at time $t$ is a random matrix of the form:
\begin{equation}
    \GDE_t = e^{-t/2} \WOE + \rnd{1-e^{-t}}^{1/2} \GOE.
\end{equation}

For $E \in \R$ we set $\kappa(E) = \abs{\abs{E}-2}$, and for $z \in \C$ we set $\kappa(z) = \kappa(\Re z)$.
We call $\rho_{\t{sc}}(x) = \frac{1}{2\pi} \sqrt{4-x^2}$ the semicircle law and $m_{\t{sc}}(z) = \half\rnd{-z+\sqrt{z^2-4}}$ the Stieltjes transform of $\rho_{\t{sc}}$.
We call the minimal $\gamma_i$ such that $\rho_{\t{sc}}(-\infty, \gamma_i] = i/N$ the $i$-th typical location (of the semicircle).
We repeatedly use the following definition:

\begin{definition}[Overwhelming probability]
    We say that the events $\crl{\calE_N : N \in \NN}$ hold with overwhelming probability if for every large $D > 0$, for $N \geq N_0(D)$:
    \begin{equation}
        \P(\calE_N) \geq 1 - N^{-D}.
    \end{equation}
\end{definition}

In section \ref{sec: Mehta Pandey} we referenced the $d$-point measure and the $d$-point correlation function, defined as follows:

\begin{definition}[$d$-point measure]\label{def: correlation function}
    Let $\la_1, ..., \la_N$ be random points.
    For $d \leq N$, the $d$-point measure is the unique Borel measure $\rho_d$ on $\R^d$ so that for $f \in C_c(\R^d)$:
    \begin{equation}
        \int f(x_1, ..., x_d) \, d\rho_d
        = N^{-d} \sum_{i \colon [d] \hookrightarrow [N]} \E\sq{f(\la_{i_1}, ..., \la_{i_d})},
    \end{equation}
    where the sum is over all injections $i$ from $\crl{1, ..., d}$ into $\crl{1, ..., N}$.
    When $\rho_d$ is absolutely continuous with respect to Lebesgue measure on $\R^d$, we let $R_d(x_1, ..., x_d)$ denote the corresponding Radon-Nikodym derivative, and call $R_d$ the $d$-point correlation function of $\la_1, ..., \la_N$.
    When $\la_1, ..., \la_N$ are eigenvalues of a random matrix $S$, we may write $R_d = R_d^S$ for clarity.
\end{definition}

\subsection{External Results}

We make extensive use of the following local law of Erd\H os, Knowles, Yau, and Yin, which is notable in that it holds for generalized Wigner ensembles without any restriction on the imaginary variance, and thus for the Mehta-Pandey ensembles (up to rescaling):

\begin{theorem}[Local law \cite{EKYaYi13}] \label{thm: local law}
    Let $S$ be a generalized Wigner ensemble.
    With overwhelming probability, uniformly in:
    \begin{equation}
        \calD = \crl{E+i\eta : \abs{E} \leq 10, N^{-1+\ee} \leq \eta \leq 10},
    \end{equation}
    we have:
    \begin{equation}
        N^{-\ee} \, \max_{i, j} \abs{G_{i, j}(z) - \d_{i, j} \, m_{\t{sc}}(z)} \leq \sqrt{\frac{\Im m_{\t{sc}}(z)}{N \eta}} + \frac{1}{N \eta} := \Pi(z).
    \end{equation}
\end{theorem}

From this estimate follow the results below, which we use throughout our paper:

\begin{theorem}[Eigenvalue rigidity \cite{EKYaYi13}] \label{thm: evalue rigidity}
    Let $S$ be a generalized Wigner ensemble.
    Then with overwhelming probability, for $1 \leq i \leq N$:
    \begin{equation}
        \abs{\la_i - \gamma_i} \leq N^\ee \, \vsg(i)^\inv.
    \end{equation}
\end{theorem}

\begin{corollary}[Perturbed local law \cite{BoHu26}*{Lemma 2.7}]\footnote{In \cite{BoHu26}, Bourgade and Huang considered Wigner matrices rather than generalized Wigner ensembles, but their techniques extend to our case without difficulty.} \label{cor: local law}
    Let $S$ be a generalized Wigner ensemble, let $1 \leq i_0 \leq j_0 \leq N$, and let $\xi$ be a random variable valued in $\C$ (if $i_0 \neq j_0$) or $\R$ (if $i_0 = j_0$) such that $\abs{\xi} \leq N^{-1/2+\ee}$ with overwhelming probability.
    Let $Q$ be self-adjoint such that for $1 \leq i \leq j \leq N$:
    \begin{equation}
        Q_{i, j} =
        \begin{cases}
            \xi & \t{if } (i, j) = (i_0, j_0) \\
            S_{ij} & \t{otherwise}.
        \end{cases}
    \end{equation}
    Then the conclusions of theorem \ref{thm: local law} still hold if we replace $G^S$ with $G^Q$.
\end{corollary}

\begin{lemma}[Microscopic local law \cite{BK}*{Lemma 10.2}] \label{lem: local law}
    Let:
    \begin{equation}
        \calD_0 = \crl{E+i\eta : \abs{E} \leq 10, 0 < \eta \leq 10}.
    \end{equation}
    Then the conclusions of corollary \ref{cor: local law} still hold if we replace $\calD$ with $\calD_0$.
\end{lemma}

\subsection{Miscellaneous Lemmas}
We conclude this section with two useful lemmas:

\begin{lemma}[Entrywise stochastic domination] \label{lem: entry domination}
    Let $S$ be a generalized Wigner ensemble.
    Then with overwhelming probability, for $1 \leq i, j \leq N$, $\abs{S_{i, j}} \leq N^{-1/2+\ee}$.
\end{lemma}

\begin{proof}
    Let $D > 0$ be large and $\ee > 0$ small.
    By Chebyshev's inequality:
    \begin{equation}
        \P\rnd{\abs{S_{i, j}} \geq N^{-1/2+\ee}} \leq C_p \, N^{-\ee p}.
    \end{equation}
    Setting $p = (D+3)/\ee$ and taking a union bound over the entries of $S$ gives the desired result.
\end{proof}

\begin{lemma}[Resolvent bound] \label{lem: resolvent bound}
    Let $S$ be a generalized Wigner ensemble.
    Then for $1 \leq i, j \leq N$, $E \in \R$, and $\eta > 0$, with $G_{i, j} = G_{i, j}(E+i\eta)$, we have:
    \begin{equation}
        \abs{G_{i, j}} \leq \eta^\inv.
    \end{equation}
    Furthermore, with overwhelming probability, when $\abs{E} > 2 + N^{-2/3+\ee}$ with $\kappa = \kappa(E)$:
    \begin{align}
        \abs{G_{i, j}} &\leq C \, \kappa^\inv, \\
        \abs{\Im G_{i, i}} &\leq N^\ee \eta \, \kappa^{-2}.
    \end{align}
\end{lemma}

\begin{proof}
Diagonalize $S$ as $U \La U^*$ and note:
\begin{equation}
    G_{i, j} = \sum_{a=1}^N U_{i, a} \, \rnd{\la_a - E - i \eta}^\inv \, \overline{U_{j, a}}.
\end{equation}
It follows by Cauchy-Schwarz that:
\begin{equation}
    \abs{G_{i, j}}
    \leq \rnd{\sum_{a=1}^N \abs{U_{i, a}}^2}^\half \, \rnd{\sum_{a=1}^N \abs{\la_a - E - i \eta}^{-2} \, \abs{U_{j, a}}^2}^\half
    \leq \min\crl{\eta^\inv, \dist\rnd{E, \sg(S)}^\inv}.
\end{equation}
This establishes the first result.
By theorem \ref{thm: evalue rigidity}, for $E > 2 + N^{-2/3+\ee}$, with overwhelming probability $\dist\rnd{E, \sg(S)} \geq \kappa/2$, and the second result follows.
To obtain the final estimate, observe (for $E > 2 + N^{-2/3+\ee}$):
\begin{equation}
    \Im G_{i, i}
    = \sum_{a=1}^N \eta \, \rnd{(\la_a-E)^2+\eta^2}^\inv \, \abs{U_{i, a}}^2
    \leq N^\ee \eta \, \kappa^{-2},
\end{equation}
as desired.
\end{proof}

\section{Propagation of universality}%
\label{sec:Dynamical invariance}

We first show: 
\begin{equation}\label{GOE-WUE}
		\GOE + \sqrt{s} \GUE \approx \GDE_{t_0} + \sqrt{s} \GUE,
\end{equation}
by a two-part dynamical scheme.
In particular, from \cite{Bo22}*{Corollary 3.3} we may construct a (dynamical) coupling such that the local (gaps) statistics for $\GDE_{t_0}$ and $\GOE$ are close, for $\vphi^C / N < t_0 < 1$.
Then, after running the $(\b = 1)$ DBM to time $t_0$, we continue instead with the $(\b = 2)$ DBM up to time $t_0 + s$, coupling the local statistics in (\ref{GOE-WUE}).

The $\b$-Dyson Brownian motion $(H_t)_{t \geq 0}$ is defined as follows.
Consider the matrix Ornstein-Uhlenbeck process:
\begin{equation}
		dH_t = \frac{1}{\sqrt{N}} dB_t - \frac{1}{2} H_t dt,
\end{equation}
where the matrix Brownian motion $B_t$ is defined casewise in $\b$:
\begin{enumerate}[(i)]
		\ii for $\b = 1$: $B$ is an $N \x N$ \emph{real symmetric} matrix such that $B_{ij}$ ($i < j$) and $B_{ii} / \sqrt{2}$ are independent standard Brownian motions, and $B_{ij} = B_{ji}$;
		\ii for $\b = 2$: $B$ is an $N \x N$ \emph{complex Hermitian} matrix such that $\sqrt{2} \Re B_{ij}, \sqrt{2} \Im B_{ij}$ ($i < j$) and $B_{ii}$ are independent standard Brownian motions and $B_{ij} = \conj{B_{ji}}$.
\end{enumerate}
If $\la_1(0) < \ldots < \la_N(0)$ then the eigenvalues $\lla(t)$ of $H_t$ are given by the strong solution of the autonomous system of SDEs:
\begin{equation}\label{e:la-dbm}
		d\la_k = \sqrt{ \frac{2}{\b N}} d\tB_k + \l( - \frac{1}{2}\la_k + \frac{1}{N} \sum_{\ell \neq k} \frac{1}{\la_k - \la_\ell} \r) dt,
\end{equation}
where the $\tB_k$'s are Brownian motions distributed\footnote{Throughout the paper, we may freely omit the tilde above $\tB$ as we never use any information about the coupling between $\tB$ and $B$.} as the $B_{kk}$'s.

The coupling proceeds as follows.
Let $\lla(t)$ be the $(\b = 1)$ DBM at equilibrium, i.e. it is the solution to the SDE given a $\GOE$ initial condition, $H_0 \overset{d}{=} \GOE$.
In particular $\lla(t) = \{\la_1(t) < \ldots < \la_N(t)\}$ is always the spectrum of some $\GOE$ matrix.
Then consider $\mmu(t)$ the solution to the same SDE, driven by the same Brownian motion, but with a $\WOE$ initial condition, $\tH \overset{d}{=} \WOE$.
Then $\mmu(t) = \{\mu_1(t) < \ldots < \mu_N(t)\}$ is the spectrum of a $\GDE_t$ matrix.
From \cite{Bo22}*{Corollary 3.3} we have that for any $k \in [\![ \a N, (1 - \a) N ]\!]$ and $\vphi^C / N < t < 1$ it holds:
\begin{equation}\label{e:gaps-relax}
		\l| (\la_{k+1}(t) - \la_k(t)) - (\mu_{k+1}(t) - \mu_k(t)) \r| \leq \frac{N^\e}{N^2 t},
\end{equation}
with overwhelming probability. 
Now, fixing $t = t_0 \in (\vphi^C/N, 1)$ we continue the process with parameter $\b = 2$ and ``initial'' conditions $\GOE_{t_0}$ and $\GDE_{t_0}$ (retaining the coupling under which (\ref{e:gaps-relax}) holds).
In particular, for $t \in [t_0, \infty)$ the eigenvalues $\lla(t)$ and $\mmu(t)$ are now driven by (\ref{e:la-dbm}) for $\b = 2$ and (still) the same Brownian motions, with initial conditions $\lla(t_0)$ and $\mmu(t_0)$, respectively.
Thus, the goal is to show that the gap comparison estimate (\ref{e:gaps-relax}) is preserved along the $(\b = 2)$ dynamics for $t \in [t_0, t_0 + s]$.

We now introduce some notation and an observable from \cite{Bo22}. For any $\nu \in [0, 1]$ let:
\begin{equation}
		x_k^{(\th)}(0) = \th \mu_k(t_0) + (1 - \th) \la_k(t_0)
\end{equation}
be the interpolation between our $\GOE_{t_0}$ and $\GDE_{t_0}$ initial conditions. Define:
\begin{equation}
		dx_k^{(\th)}(t) = \sqrt{ \frac{2}{\b N}} dB_k(t) + \l( - \frac{1}{2}x_k^{(\th)}(t) + \frac{1}{N} \sum_{\ell \neq k} \frac{1}{x_k^{(\th)}(t) - x_\ell^{(\th)}(t)} \r) dt, \quad t \in [0, s].
\end{equation}
Then $\g u_k^{(\th)}(t) = e^{t/2} \frac{d}{d\th} x_k^{(\th)} (t)$ satisfies the non-local equation:
\begin{equation}\label{e:discrete-parabolic}
		\frac{d}{dt} \g u_k^{(\th)}(t) = \l( \cal B \g u^{(\th)} \r)(k),
\end{equation}
where:
\begin{equation}
		(\cal B u)(k) = (\cal B(t) u_t)(k) = \frac{1}{N}\sum_{\ell \neq k} \frac{u_t(\ell) - u_t(k)}{(x_k^{(\th)}(t) - x_\ell^{(\th)}(t))^2}.
\end{equation}
From now on we fix $\th \in (0, 1)$ and omit it for the sake of presentation. A key idea from \cite{Bo22} is to study the observable:
\begin{equation}
		f_t(z) := e^{-t/2} \sum^{N}_{k=1}  \frac{\g u_k(t)}{x_k(t) - z},
\end{equation}
which satisfies a stochastic transport equation whose (complex) characteristics are not too bad to handle. Explicitly, the dynamics of $f$ are given, to leading order, by the equation:
\begin{equation}
		\bd_t h = \frac{\sqrt{z^2 - 4}}{2} \bd_z h,
\end{equation}
whose characteristics are: 
\begin{equation}\label{e:zt}
		z_t = \frac{e^{t/2} \l( z + \sqrt{z^2 - 4} \r) + e^{-t/2} \l( z - \sqrt{z^2 - 4} \r)}{2}.
\end{equation}
In particular, we have the approximation $f_t(z) \approx f_0(z_t)$. Moreover, these characteristic estimates hold in general for observables of the type:
\begin{equation}
		f_t(z) = e^{-t/2} \sum^{N}_{k=1}  \frac{\g v_k(t)}{x_k(t) - z},
\end{equation}
so long as $\g v_k(t)$ solves the non-local parabolic equation (\ref{e:discrete-parabolic}). For our purposes, it is especially convenient to consider the ``heat'' kernel $\g d^\ell(s)$ of (\ref{e:discrete-parabolic}), i.e:
\begin{align*}
		\frac{d}{ds} \g d_k^\ell(s) &= \l( \cal B \g d^\ell \r)(k) \\
		\g d_k^\ell(0) &= \d_k^\ell.
\end{align*}
Denote by $\cal U(s, t)$ the semigroup associated to $\cal B$, i.e. it satisfies $\cal U \geq 0$, $\cal U(s, s) = \id$, $\cal U \1 = \1$ and:
\begin{equation}
		\bd_t \cal U(s, t) = \cal B(t) \cal U(s, t), \quad \bd_s \cal U(s, t) = -\cal U(s, t) \cal B(s) .
\end{equation}
We import the following estimate on the heat kernel, from \cite{BoCi26}*{Proposition 4.5}:

\begin{proposition}
		Consider the initial condition $\g d^\ell_k(0) = \d_{k,\ell}$. Then, for any $0 < s \leq 1$ and uniformly in $1 \leq \ell, k \leq N$, it holds:
		\begin{equation}\label{e:general-kernel-est}
				\l|\g d^\ell_k(s)\r| \leq \vphi^C \frac{1/N + s}{N|\ga_k^s - \ga_\ell|^2},
		\end{equation}
		with overwhelming probability. Above, we used the notation $\ga_k^t := \lim_{\e \downarrow 0} (\ga_k + \i \e)_t$.
\end{proposition}

\begin{lemma}[Invariance of H\"older regularity along $(\b=2)$ dynamics]\label{lem: invariance of holder regularity}
		Suppose H\"older regularity holds at initial time $s = 0$, i.e. with overwhelming probability we have:
		\begin{equation}\label{a:u0-holder}
				|\g u_{k+1}(0) - \g u_k(0)| = O \l( \frac{N^\e}{N^2 t_0} \r) \quad \t{for all} \quad k \in [\![ \a N, (1 - \a) N ]\!].
		\end{equation}
		Then it holds for all $s \in [0, 1]$:
		\begin{equation}
				|\g u_{k+1}(s) - \g u_k(s)| = O \l( \vphi^C \frac{N^\e}{N^2 t_0}( 1 + Ns) \r) \quad \t{for all} \quad k \in [\![ \a N, (1 - \a)N ]\!],
		\end{equation}
		with overwhelming probability.
\end{lemma}

\begin{proof}
		Note that for $k, \ell \in [\![ \a N, (1 - \a) ]\!]$ the kernel estimate (\ref{e:general-kernel-est}) reads:
		\begin{equation}\label{e:dkl-est-bulk}
				|\g d_k^\ell(s)| \leq \vphi^C \frac{1 + N s}{(1 + Ns)^2 + (k - \ell)^2},
		\end{equation}
		with overwhelming probability. Fix $k \in [\![ \a N, (1 - \a) N]\!]$. Using the decomposition $\g u(0) = \sum_{\ell=1}^N \g d^\ell(0) \g u_\ell(0)$, we may rewrite the differences as follows:
		\begin{align*}
				\g u_{k+1}(s) - \g u_k(s) &= \l( \cal U_{0, s} \g u(0) \r)(k+1) - \l( \cal U_{0,s} \g u(0) \r)(k) \\ 
										  &= \sum_{\ell=1}^N \g d^\ell_{k+1}(s) \g u_\ell(0) - \sum_{\ell = 1}^N \g d_k^\ell(s)   \g u_\ell(0) \\
										  &= \sum^{N}_{\ell=1} \g d_{k+1}^\ell(s) \l[ \g u_\ell(0) - \g u_k(0) \r] - \sum_{\ell = 1}^N \g d_k^\ell(s) \l[ \g u_\ell(0) - \g u_k(0) \r] + \g u_k(0) \sum^{N}_{\ell=1} \l[ \g d_{k+1}^\ell(s) - \g d_k^\ell(s) \r].
		\end{align*}
		However, note that the third sum vanishes since:
		\begin{equation}
				\sum^N_{\ell = 1} \g d_k^\ell(s) = \cal U_{0,s} \l( \sum^{N}_{\ell=1} \g d^\ell(0) \r)(k) = \1 (k) = 1,
		\end{equation}
		where $\1 \equiv 1$ on $[\![N]\!]$ is the all-ones vector. Therefore, we are left to bound the first two sums; this can be done using the initial regularity (\ref{a:u0-holder}) and the regularity of the kernel (\ref{e:dkl-est-bulk}). Precisely, we may write:
		\begin{multline*}
				\l| \sum^{N}_{\ell=1}  \g d_{k}^\ell(s) \l[\g u_\ell(0) - \g u_k(0)\r] \r| \\
				\leq \vphi^C \frac{N^\e}{N^2 t_0}\sum_{\ell \in [\![ \frac{\a}{2} N, (1 - \frac{\a}{2}) N]\!]} \frac{1 + Ns}{(1 + Ns)^2 + (k - \ell)^2} \* |k - \ell| \\
				\qquad\qquad\qquad\qquad  +   \frac{\vphi^C}{N \max \l( (\hat k/N)^{1/3}, t_0 \r)} \sum_{\ell \in [\![ N ]\!] \- [\![ \frac{\a}{2} N, (1 - \frac{\a}{2}) N]\!]} \frac{1 + Ns}{(1 + Ns)^2 + (k - \ell)^2} \\
				\leq \vphi^C \frac{N^\e}{N^2 t_0} \l( 1 + Ns \r) \l\{ \int_{-2+\d}^{2-\d} \frac{ |x - \ga_k|}{(x - \ga_k)^2 + (1/N + s)^2} d\rho_{sc}(x) + O(1/N) \r\} + \frac{\vphi^C}{N \max \l( (\hat k/N)^{1/3}, t_0 \r)} \frac{\a N}{N^2}
		\end{multline*}
		Now, since the contribution inside the curly brackets is at most $O(\log(1/(1/N + s))$ and the second term is negligible compared to the first, the result follows.
\end{proof}

We now consider the case of the edge. The analogous result of (\ref{e:gaps-relax}) for the edge (see \cite{Bo22}*{Equation (2.18)}) reads:
\begin{equation}
		\l| \g u_k(t) \r| \leq \frac{N^\e}{N \max \l( (\hat k/N)^{\frac{1}{3}}, t \r)} \quad \t{ for all } \quad k \in [\![N]\!],\quad 0 \leq t \leq 1,
\end{equation}
with overwhelming probability. 
Here is the analogous propagation estimate to Lemma \ref{lem: invariance of holder regularity} in the edge.

\begin{lemma}[Propagation of regularity in the edge]
		Suppose regularity holds in the edge at initial time $s = 0$, i.e. with overwhelming probability we have:
		\begin{equation}
				|\g u_{k}(0)| = O \l( \frac{N^\e}{N \max \l( (\hat k/ N)^{\frac{1}{3}}, t_0 \r)} \r) \quad \t{for all} \quad k \in [\![ N ]\!].
		\end{equation}
		Then it holds, for all $s > 0$:
		\begin{equation}
				|\g u_k(s)| = O \l( \frac{N^\e}{N t_0 }\r) \quad \t{for all} \quad k \in [\![ N ]\!],
		\end{equation}
		with overwhelming probability.
\end{lemma}

\begin{proof}
		Indeed, we may write 
		\begin{align*}
				|\g u_k(s)| = | (\cal U_{0,s} \g u(0))(k)| 
							= \l| \sum_{\ell=1}^N \g d_k^{\ell}(s) \g u_\ell(0) \r| 
							\leq \lV \g u(0) \rV_{\infty} \underbrace{\sum^{N}_{\ell=1} \g d_k^{\ell}(s)}_{=1} 
							\lesssim \frac{N^\e}{N t_0},
		\end{align*}
		which holds for any $s > 0$ and $k \in [\![ N ]\!]$.
\end{proof}

Recall that we denote:
\begin{align*}
		S_b &= A + a N^{-1/2} X, \qquad S_e = A + a N^{-1/6} X, \\
		T_b &= G + a N^{-1/2} Y, \qquad T_e = G + a N^{-1/6} Y,
\end{align*}
where $A$ is a WOE, $G$ is a GOE, $X$ is a WUE independent of $A$, and $Y$ is a GUE independent of $G$. Furthermore, letting $0 < t_0 < N^{-\e}$, let $B$ be the $GDE_{t_0}$ approximating $A$ (see definition \ref{def: gaussian divisible approximation}), and set:
\begin{align*}
		\hat S_b &= B + a N^{-1/2} X, \qquad \hat S_e = B + a N^{-1/6} X, \\
		\hat T_b &= B + a N^{-1/2} Y, \qquad \hat T_e = B + a N^{-1/6} Y.
\end{align*}
We now arrive at the main result of this section, concerning the approximation of $T_b$ by $\hat T_b$ (and $T_e$ by $\hat T_e$). That is, integrating in $0 \leq \nu \leq 1$ yields (for $s = O(N^{-1})$ in the bulk and $s = O(N^{-1/3})$ at the edge):

\begin{proposition} \label{prop: dynamics}
	Let $\varphi^C/N<t_0<1$.
	Then for $i \in [\![\a N, (1 - \a) N]\!]$, with overwhelming probability:
	\begin{equation}\label{e:p-gaps-GDE}
		\l| \cal G_i\rnd{\GOE + aN^{-\frac{1}{2}} \GUE} - \cal G_i\rnd{\GDE_{t_0}+aN^{-\frac{1}{2}} \GUE} \r| < \frac{N^\e}{N^{2} \, t_0}.
	\end{equation}
	At the edge, or for any $k \in [\![ N]\!]$, with overwhelming probability:
	\begin{equation}\label{e:p:edge-GDE}
			\l| \la_i\rnd{\GOE + aN^{-\frac{1}{6}} \GUE} - \la_i\rnd{\GDE_{t_0} + aN^{-\frac{1}{6}} \GUE} \r| < \frac{N^\e}{N \, t_0}.
	\end{equation}
\end{proposition}

\section{Two-moment matching}%
\label{sec:Moment matching}

We now show:
\begin{equation}\label{eq: two-moment universality}
    \GDE_{t_0} \, + \, \sqrt{s} \, \GUE
    \approx \GDE_{t_0} \, + \, \sqrt{s} \, \WUE^*,
\end{equation}
by moment matching to second order.
Our argument generalizes to the case where $\GDE_{t_0}$ is replaced by $\WE$, so we will state results in this generality.
We begin with the following definitions:

\begin{definition}[Moment matching to order $p$]\label{def: moment match}
    Let $X$ and $Y$ be random matrices.
    We say that the moments of $X$ and $Y$ match to order $p$ if for each $k_1+k_2 \leq p$ and $1 \leq i, j \leq N$:
    \begin{equation}
        \EE\sq{\rnd{\Re X_{i, j}}^{k_1} \, \rnd{\Im X_{i, j}}^{k_2}} = \EE\sq{\rnd{\Re Y_{i, j}}^{k_1} \, \rnd{\Im Y_{i, j}}^{k_2}}.
    \end{equation}
\end{definition}

\begin{definition}[Lindeberg swap] \label{def: lindenberg swap}
    Let $S$ and $T$ be generalized Wigner ensembles whose moments match to second order.
    Fix an ordering $(i_n, j_n)$ of the indices $1 \leq i \leq j \leq N$.
    We define the swapped matrix $Q^{(n)}$ to be self-adjoint such that:
    \begin{equation}
        Q^{(n)}_{i_m, j_m} =
        \begin{cases}
            T_{i_m, j_m} & \t{if } m < n, \\
            S_{i_m, j_m} & \t{if } m > n, \\
            0 & \t{if } m=n,
        \end{cases}
    \end{equation}
    leaving implicit the dependence on $S$, $T$, and our choice of ordering.
    For $\xi$ in $\C$ we introduce a perturbation matrix $\D^{(n)}(\xi)$, self-adjoint such that:
    \begin{equation}
        \D^{(n)}(\xi)_{i_m, j_m} =
        \begin{cases}
            \xi & \t{if } m=n \t{ and } i_n \neq j_n, \\
            \Re(\xi) & \t{if } m=n \t{ and } i_n = j_n, \\
            0 & \t{otherwise.}
        \end{cases}
    \end{equation}
    In practice, $\xi$ will be real whenever $i_n = j_n$; we include the second case to simplify our theorem statements.
    To ease notation, we will often suppress $n$ and use the shorthand $Q(\xi) = Q+\Delta(\xi)$ and $G^{(\xi)} = G^{Q(\xi)}$.
\end{definition}

We will prove the following propositions:
\begin{proposition}[Bulk estimate] \label{prop: moment matching}
    Let $F \colon \R^d \rightarrow \R$ be supported on $B_L(0)$ with $\pp_1 \cdots \pp_d \, F \in C^1$.
    Then there exists a constant $C=C_{L, d, F}$ dependent on $L$, $d$, and $\norm{\pp_1 \cdots \pp_d \, F}_{C^1}$ such that for $\bs{i} \in [\![1, N-1]\!]^d$:
    \begin{equation}
        \abs{\EE\sq{F\rnd{\hat\calG_{\bs{i}}\rnd{\WE + a N^{-1/2} \, \GUE}} - F\rnd{\hat\calG_{\bs{i}}\rnd{\WE + a N^{-1/2} \, \WUE^*}}}} 
        \leq C_{L, d, F} \, N^{\ee-1/7}.
    \end{equation}
\end{proposition}

\begin{proposition}[Edge estimate] \label{prop: edge matching}
    Let $F$ and $C_{L, d, F}$ be as in proposition \ref{prop: moment matching}. Then for $\bs{i}$ at the edge:
    \begin{equation}
        \abs{\EE\sq{F\rnd{\hat\la_{\bs{i}}\rnd{\WE + a N^{-1/6} \, \GUE}} - F\rnd{\hat\la_{\bs{i}}\rnd{\WE + a N^{-1/6} \, \WUE^*}}}} 
        \leq C_{L, d, F} \, N^{\ee-1/6}.
    \end{equation}
\end{proposition}

Our approach is analogous to the Green's function comparison theorem of Erd\H os-Yau-Yin \cites{ErYaYi12, ErdYauYin2012}, but due to the $N^{-1/2}$ prefactor in the bulk and $N^{-1/6}$ prefactor at the edge, only two matched moments are required.
Using our regularity assumptions on $F$, we write $\EE\sq{F(\hat\calG)}$ in terms of a mollification $\EE\sq{\calJ}$ of the gap CDF in the bulk, and of the eigenvalue CDF at the edge, smoothed at some scale $N^\ee \, \eta_d$ smaller than the natural fluctuations of $\calG$ in the bulk, and of $\la$ at the edge (see definition \ref{def: smooth ecount} and lemmas \ref{lem: eigencount controls eigengaps} and \ref{lem: gap CDF comparison}).
We replace the entries of $S = \WE + \sqrt{s} \, \GUE$ with those of $T = \WE+\sqrt{s} \, \WUE^*$ one at a time, at each step perturbing $\EE\sq{\calJ}$ by at most:
\begin{equation}
    \sum_{k=0}^2 \abs{\EE\sq{\pp^k_\xi \calJ(Q)}} \abs{\EE\sq{S_{i, j}^k - T_{i, j}^k}} + \norm{\pp_\xi^3 \calJ(Q)}_\infty \, \rnd{s/N}^{3/2},
\end{equation}
where $(s/N)^{3/2}$ controls $\sqrt{s} \, \GUE_{i, j}$ and $\sqrt{s} \, \WUE_{i, j}$, and $\pp_\xi^k$ is shorthand for a linear combination of mixed derivatives in $\Re \, \xi$ and $\Im \, \xi$ of order $k$ whose precise form is given by Taylor's theorem (see lemma \ref{lem: gap CDF comparison}).

Since $S$ and $T$ match to second order, the first two terms disappear.
After $O(N^2)$ swaps, our error is thus of order $N^{-1} \, \norm{\pp^3 \calJ}_\infty$ in the bulk and $\norm{\pp^3 \calJ}_\infty$ at the edge.
We apply Cauchy's integral formula along a rectangular contour of height $O(\eta_h)$ to write $\calJ$ as a function of $\rnd{\eta \Tr G}|_{\crl{\eta_d \leq \abs{\eta} \leq \eta_h}}$ (the microscopic fluctuations, which come from the poles of our statistic) and $\Tr G|_{\crl{\abs{\eta} \geq \eta_h} \cup \crl{\abs{E} \geq 3}}$ (the macroscopic influence, which comes from the integral along the contour; see lemma \ref{lem: count statistic} and the exposition that precedes it).
Intuitively, it suffices to consider $\Tr G$ on the domain $\crl{\abs{\eta} \geq \eta_d} \cup \crl{\abs{E} \geq 3}$ because $\calJ$ is blind to fluctuations below scale $N^\ee \, \eta_d$: this is why we consider $\EE\sq{\calJ}$ instead of working with the CDF directly.

We use the local law (theorem \ref{thm: local law}) to bound the microscopic fluctuations:
\begin{equation}
    \abs{\pp^k \rnd{\eta \Tr G}} \leq N^{1+\ee} \, \eta \, \rnd{N^\inv+\Pi^2+\Pi^{k+1}},
\end{equation}
(see lemmas \ref{lem: Lindenberg Estimates} and \ref{lem: count statistic}).
Summing over the poles of our statistic yields an error of leading order $N^{1+\ee} \, \eta \, \Pi^2$, which is well behaved for $\eta_h = O(1), \eta_d = O(N^\inv)$ in the bulk and $\eta_h, \eta_d = O(N^{-2/3})$ at the edge.
Note that $\eta_d = O(N^{-2/3})$ is acceptable at the edge because the edge gaps fluctuate at the $N^{-2/3}$ scale; if the edge gaps instead fluctuated at the bulk $N^\inv$ scale, then this choice of $\eta_d$ would be invalid.

Using the same approach, we bound the macroscopic influence by $N^\ee$, which is acceptable in the bulk, but causes problems at the edge.
We overcome this obstacle by designing $\calJ$ to reflect the fact that only the $O(N^{1/3+\ee})$ eigenvalues near the left edge have real influence over the behavior of gaps in that region.
In this way, we reduce the macroscopic influence at the left edge to $O(N^{-1/3+\ee})$ (see lemma \ref{lem: count statistic}), and symmetry gives an identical bound at the right edge.\footnote{More precisely, one can use symmetry to define a statistic with the same intuitive interpretation as $\calI$ (see definition \ref{def: smooth ecount}) such that the analogue of lemma \ref{lem: count statistic} holds at the right edge.
One can then use both $\calI$ and this statistic in the definition of $\calJ$ to obtain a version of lemma \ref{lem: edge CDF comparison} that holds for $\bs{i}$ with some entries at the left edge, and some entries at the right.
We use the upgraded lemma to prove proposition \ref{prop: edge matching}, but to ease exposition we only carefully establish the simplified version; the omitted details are tedious but straightforward.}
It follows that the set of acceptable $\eta_d$ is nonempty; we optimize over all acceptable $\eta_d$ to obtain the quantitative estimates in proposition \ref{prop: moment matching}.

Our proof includes several technical details which would be unwieldy to explain here (see for instance the parameter $\bfb$ in lemma \ref{lem: eigencount controls eigengaps}).
We will build slowly towards the definition of $\calJ$, and treat complications as they arise.
We begin by using the local law to bound $\pp^k \Tr G$:


\begin{lemma}[Green's function comparison] \label{lem: Lindenberg Estimates}
    Let $Q$, $\Delta(\xi)$, and $G^{(\xi)}$ be as in definition \ref{def: lindenberg swap}.
    Then for $k_1 + k_2 = k \geq 1$, uniformly in $\calD_0$, for $\abs{\xi_0} \leq N^{-1/2+\ee}$, with overwhelming probability:
    \begin{equation}
        \abs{\pp_{\Re \xi}^{k_1} \, \pp_{\Im \xi}^{k_2} \, \Tr G^{(\xi_0)}}
        \leq N^\ee \rnd{1 + N \;  \Pi^2 + N \, \Pi^{k+1}}.
    \end{equation}
\end{lemma}

\begin{proof}
We first expand $G^{(\xi)}$ about $\xi_0$ via the resolvent identity:
\begin{equation}
    G^{(\xi)}
    = \sum_{\ell=0}^{k-1} \,  \rnd{-G^{(\xi_0)} \, \D(\xi-\xi_0)}^\ell \, G^{(\xi_0)} + \, \rnd{-G^{(\xi_0)} \, \D(\xi-\xi_0)}^k \, G^{(\xi)}.
\end{equation}
We see:
\begin{equation}
    \pp_{\Re \xi}^{k_1} \, \pp_{\Im \xi}^{k_2} \, G^{(\xi_0)}
    = k_1! \, k_2! \sum_{\pi \in \calS_{k_1, k_2}} \rnd{ \, \prod_{s=1}^k -G^{(\xi_0)} \, \D^{[\pi(s)]} } \, G^{(\xi_0)},
\end{equation}
where $\D^{[1]} = \D(1)$, $\D^{[2]} = \D(i)$, and $\calS_{k_1, k_2}$ is the collection of all maps $\pi$ from $\crl{1, \ldots, k}$ to $\crl{1, 2}$ such that $\abs{\pi^\inv\sq{\crl{\iota}}}=k_\iota$ for $\iota = 1, 2$.
Thus for $1 \leq i, j \leq N$ we have (suppressing $\xi_0$):
\begin{equation}
    \abs{\pp_{\Re \xi}^{k_1} \, \pp_{\Im \xi}^{k_2} \, G_{i, j}} 
    \leq k_1! \, k_2! \sum_{\pi \in \calS_{k_1, k_2}} \sum_{\overset{\crl{a_\iota, b_\iota} = \crl{i_n, j_n}}{\iota = 1, ..., k}} 
    \abs{G_{i, a_1} \, G_{b_1, a_2} \cdots G_{b_{k-1}, a_k} \, G_{b_k, j}}.
\end{equation}
By lemma \ref{lem: local law} we thus have, with overwhelming probability:
\begin{equation}
    \abs{\pp_{\Re \xi}^{k_1} \, \pp_{\Im \xi}^{k_2} \, G_{i, j}} \leq
    N^\ee \rnd{\d_* \abs{m_{\t{sc}}} +  \Pi}^2 \rnd{\abs{m_{\t{sc}}} + \Pi}^{k-1},
\end{equation}
where $\d_* = 1$ if either $i$ or $j$ equals either $i_n$ or $j_n$, and $\d_* = 0$ otherwise.
The result now follows by the triangle inequality.
\end{proof}

Next, we consider a smoothed version of the eigenvalue counting function.
We will use lemma \ref{lem: Lindenberg Estimates} to control this object, then use this object to build $\calJ$:
\begin{definition}[Smoothed eigencount] \label{def: smooth ecount}
    Fix a smoothing parameter $0 < \eta_d<N^{-\ee}$ (we will ultimately consider $\eta_d$ at the submicroscopic scale).
    For $E \in [-3, 3]$, we call:
    \begin{equation}
        h_E(z) = \rnd{1 + \exp\rnd{\frac{z-E}{\eta_d}}}^\inv,
    \end{equation}
    the smoothed Heaviside function at $E$.
    Let $\psi$ be a smooth nonincreasing function, bounded below by $0$ and above by $1$, with $\norm{\psi^{(3)}}_\infty \leq C$, such that $\psi(\la) = 1$ for $\la \leq -2/3$ and $\psi(\la)=0$ for $\la \geq -1/3$.
    Set $E_0 = 2+N^{-2/3+2\ee}$ and $\hslash_E(z) = h_E(z) \, h_{E_0}(-z)$.
    We call:
    \begin{equation}
        \calI^S_i(E) = \psi\rnd{\Tr \hslash_E(S) -i},
    \end{equation}
    the $i$-th eigencount indicator at $E$ (leaving implicit the dependence on $\eta_d$).
    Intuitively (since eigenvalue rigidity ensures the eigenvalues of $S$ are, with high probability, greater than $-E_0$):
    \begin{equation}
        \calI_i^S(E) \approx \psi\rnd{\#\crl{\t{eigenvalues of $S$ below $E$}} - i}
        = \1(\la_i > E).
    \end{equation}
    We defer the details of this approximation to the proof of lemma \ref{lem: eigencount controls eigengaps} (see equation \ref{eq: I approx CDF}).
\end{definition}

We use $\hslash$ instead of $h$ in our definition of $\calI$ to emphasize the fact that for $E$ at the left edge, only the first $N^{1/3+\ee}$ eigenvalues of $S$ exert forces that significantly affect $\calI(E)$.
Note that $h_E$ has a simple pole at each $z_k = E + \i \pi \eta_d \, (2k+1)$ ($k \in \Z$), and that each pole has residue $-\eta_d$.
Similarly, $h_{E_0}(-z)$ has a simple pole at each $\hat z_k = -E_0 + i\pi\eta_d \, (2k+1)$, and each has residue $\eta_d$.
Let $\calC$ be a rectangle in $\C$, symmetric about the real and imaginary axes, of width $8$ and height $4\pi \eta_d \, \lceil \eta_h \, \eta_d^\inv \rceil = O(\eta_h)$, where $\eta_d \leq \eta_h \leq 1$ will be optimized later.
We have $\hslash_E = O(1)$ on $\calC$ (since $\calC$ is bounded away from the singularities of $\hslash_E$).
Furthermore, the eigenvalues of any $\WE$ are with high probability encircled by $\calC$ (see theorem \ref{thm: evalue rigidity}, eigenvalue rigidity).
By the Cauchy integral formula (for $E \neq -E_0$):
\begin{equation}\label{eq:Cauchy Integral}
    \Tr \hslash_E(S) = -\frac{1}{2\pi i} \int_\calC \hslash_E \, \Tr G \, dz - \eta_d \sum_{z_k \in \t{Int}(\calC)} h_{E_0}(-z_k) \, \Tr G(z_k) +  \eta_d \sum_{\hat z_k \in \t{Int}(\calC)} h_E(\hat z_k) \, \Tr G(\hat z_k).
\end{equation}
We use this representation to derive the following lemma:

\begin{lemma}[Eigencount comparison] \label{lem: count statistic}
    Let $Q$ and $\D(\xi)$ be as in definition \ref{def: lindenberg swap}.
    Let $E \in [-3, 3]$ with $\abs{E+E_0} \geq \eta_d$, let $k_1 + k_2 = k \geq 1$, and suppose $\abs{\xi_0} \leq N^{-1/2+\ee}$.
    Then with overwhelming probability:
    \begin{equation}
        \abs{\pp^{k_1}_{\Re \xi} \pp^{k_2}_{\Im \xi} \, \Tr \hslash_E\rnd{Q + \D(\xi_0)}} \leq N^\ee \, \rnd{1 + \Pi + \Pi^k},
    \end{equation}
    where $\Pi = \max\crl{\Pi(E+i\eta_d), \Pi(-E_0+i\eta_d)}$.
    When $\kappa(E) \leq N^{-2/3+\ee} \leq N^{-\ee} \, \kappa(E_0)$ and $E < 0$ (viz. at the left edge, bounded away from $-E_0$) with $\eta_d < N^{-2/3}$, we have the improved estimate:
    \begin{equation}
        \abs{\pp^{k_1}_{\Re \xi} \pp^{k_2}_{\Im \xi} \, \Tr \hslash_E} \leq N^\ee \, \rnd{N^{-1/3} + \Pi + \Pi^k}.
    \end{equation}
\end{lemma}

\begin{proof}
Let $G = G^{(\xi)}=G^{Q+\D(\xi)}$, $\pp_\xi = \pp^{k_1}_{\Re \xi} \pp^{k_2}_{\Im \xi}$, and $\Pi_h = \sup\crl{\Pi(E'+i\eta_h) : \abs{E'+2} \leq N^{-2/3+\ee}}$.
Note $h_E(z) = O(1)$ on the poles of $h_{E_0}(-z)$ and vice versa.
We thus have the estimate:
\begin{equation} \label{eq: crude estimate}
    \abs{\pp_\xi \, \Tr \hslash_E}
    \leq \frac{1}{2\pi} \int_\calC \abs{\hslash_E} \, \abs{\pp_\xi \Tr G} \, dz + C \, \eta_d \sum_{i\eta \in \t{Int}(\calC)} \abs{\pp_\xi \Tr G(E+i\eta)} + \abs{\pp_\xi \Tr G(-E_0+i\eta)}.
\end{equation}
Recall that $\abs{\hslash_E} \leq C$ on $\calC$, and apply lemma \ref{lem: Lindenberg Estimates} (which extends via symmetry to $z$ in the lower half-plane) to bound $\abs{\pp_\xi \Tr G}$.
Note that $\abs{\hslash_E}$ is exponentially small to the left of $-E_0-N^\ee \, \eta_d$ and to the right of $E+N^\ee\eta_d$ (and that a function of $\Pi_h$ controls $\pp_\xi \Tr G(z)$ on the remaining portion of the contour).
Let $\Pi_{\t{max}}(\eta) = \max\crl{\Pi(E+i\eta), \Pi(-E_0+i\eta)}$ and observe:
\begin{align}
    \abs{\pp_\xi \, \Tr \hslash_E}
    &\leq N^\ee \rnd{1+N\Pi^2_h+N\Pi^{k+1}_h} + N^{1+\ee} \, \eta_d \sum_{i\eta \in \t{Int}(\calC)} \rnd{N^\inv+\Pi_{\t{max}}(\eta)^2+\Pi_{\t{max}}(\eta)^{k+1}} \label{eq: eq with a sum} \\
    &\leq N^\ee \rnd{1+N\Pi^2_h+N\Pi^{k+1}_h} + N^\ee \rnd{1 + \Pi + \Pi^k}, \label{eq: no more sum}
\end{align}
in the bulk.
At the left edge, $\hslash_E$ is only nontrivial on a small portion of $\calC$ (this is why we used $\hslash$ instead of $h$ in our definition of $\calI$), and $\Im m_{\t{sc}}(E+i\eta_h)$ and $\Im m_{\t{sc}}(-E_0+i\eta_h)$ are controlled by $\max\crl{N^{-1/3}, \eta_h^{1/2}}$, so we get the improved estimate:
\begin{equation}
    \abs{\pp_\xi \, \Tr \hslash_E}
    \leq N^{-2/3+\ee} \rnd{1+N\Pi_h^2+N\Pi^{k+1}_h} + N^\ee \rnd{N^{-1/3} + \eta_h^{1/2} + \Pi + \Pi^k}.
\end{equation}
Take $\eta_h = 1$ in the bulk and $\eta_h = N^{-2/3}$ at the edge; the result follows as claimed.
\end{proof}

\begin{lemma}[Eigencount controls eigengaps] \label{lem: eigencount controls eigengaps}
    Let $S$ be a generalized Wigner ensemble and $i \in [\![1, N-1]\!]$.
    Let $0 < \bfb < N^{-\ee}$, $\eta_d = \vsg(i)^\inv \, \bfb$, $\eta = N^\ee \eta_d$, and $\b_q = \b_{q, i} = \gamma_i + q \, \eta$.
    Then with overwhelming probability, for $0 < u \leq C \vsg(i)^\inv$ (suppressing $S$):
    \begin{align}
        \1\rnd{\calG_i \geq u} - e^{-N^\ee}
        &\leq 1 - \sum_{\abs{q} \leq \bfb^\inv} \calI_i\rnd{\b_q + \eta} \rnd{\calI_{i+1}\rnd{\b_{q-1}+u-\eta} - \calI_{i+1}\rnd{\b_q+u-\eta}} \\
        &\leq \1\rnd{\calG_i \geq u - 5\eta} + e^{-N^\ee}.
    \end{align}
\end{lemma}

\begin{proof}
With overwhelming probability:
\begin{equation}\label{eq: I approx CDF}
    \calI_i\rnd{E+\eta} - e^{-N^\ee} \leq \1\rnd{\la_i > E} \leq \calI_i\rnd{E-\eta} + e^{-N^\ee}.
\end{equation}
To make use of this relationship, we divide up our probability space according to the location of the $i$-th gap.
Let $r = \left\lfloor \bfb^\inv \right\rfloor$.
By theorem \ref{thm: evalue rigidity}, with overwhelming probability $\la_i$ lives within distance $r \eta$ of $\gamma_i$, so that:
\begin{align}
    \1\rnd{\calG_i \geq u}
    &\leq \sum_{\abs{q} \leq r} \1\rnd{\la_i \in [\b_q, \b_{q+1}), \la_{i+1} \in [\b_q+u, \infty)} \\
    &\leq \sum_{\abs{q} \leq r} \1\rnd{\la_i \in [\b_q, \b_{q+1})} \, \calI_{i+1}\rnd{\b_q + u - \eta} + e^{-N^\ee}.
\end{align}
Summation by parts yields:
\begin{align}
    \1\rnd{\calG_i \geq u}
    &\leq \sum_{\abs{q} \leq r} \, \1\rnd{\la_i \geq \b_q} \rnd{\calI_{i+1}\rnd{\b_q+u- \eta} - \calI_{i+1}\rnd{\b_{q-1}+u- \eta}} \\
    &\phantom{\leq} + \1\rnd{\la_i \geq \b_{-r}} \calI_{i+1}\rnd{\b_{-r -1} + u-\eta}
    - \1\rnd{\la_i \geq \b_{r + 1}} \, \calI_{i+1}\rnd{\b_r + u-\eta}
    + e^{-N^\ee}.
\end{align}
A second application of eigenvalue rigidity now reveals that with overwhelming probability:
\begin{equation}
    \1\rnd{\calG_i \geq u} \leq
    \sum_{\abs{q} \leq r} \calI_i \rnd{\b_q + \eta} \rnd{\calI_{i+1}\rnd{\b_q+u- \eta} - \calI_{i+1}\rnd{\b_{q-1} + u - \eta}} + 1 + e^{-N^\ee}.
\end{equation}
Analogous logic shows that with overwhelming probability:
\begin{align*}
    \1\rnd{\calG_i \geq u - 5 \eta}
    &\geq \sum_{\abs{q} \leq r} \1\rnd{\la_i \in [\b_q+2\eta, \b_{q+1} + 2\eta), \la_{i+1} \in [\b_{q+1}-3\eta + u, \infty)} \\
    &= \sum_{\abs{q} \leq r} \1\rnd{\la_i \in [\b_q+2\eta, \b_{q+1} + 2\eta), \la_{i+1} \in [\b_q-2\eta + u, \infty)} \\
    &\geq \sum_{\abs{q} \leq r} \1\rnd{\la_i \in [\b_q+2\eta, \b_{q+1} + 2 \eta)} \, \calI_{i+1}\rnd{\b_q - \eta + u} - e^{-N^\ee} \\
    &\geq \sum_{\abs{q} \leq r} \1\rnd{\la_i \in [\b_q+2\eta, \infty)} \rnd{\calI_{i+1}\rnd{\b_q-\eta+u} - \calI_{i+1}\rnd{\b_{q-1}-\eta+u}} + 1 - e^{-N^\ee} \\
    &\geq \sum_{\abs{q} \leq r} \calI_i\rnd{\b_q + \eta} \, \rnd{\calI_{i+1}\rnd{\b_{q}-\eta+u} - \calI_{i+1}\rnd{\b_{q-1}-\eta+u}} + 1 - e^{-N^\ee},
\end{align*}
where we used $u \leq C \vsg(i)^\inv$ to estimate the boundary term $\1\rnd{\la_i \geq \b_{-r}+2\eta} \calI_{i+1}(\b_{-r-1}-\eta+u) \geq 1 - e^{-N^\ee}$ in the second-to-last inequality.
The result follows as claimed.
\end{proof}

\begin{lemma}[Gap CDF comparison]\label{lem: gap CDF comparison}
    Let $0 < \bfb < N^{-\ee}$.
    Consider $\bs{i} = (i_1, ..., i_d) \in [\![ 1, N-1]\!]^d$ and $0 \leq \bs{u} \leq C\vsg(\bs{i})^\inv$.
    Set $\bs{\eta} = N^\ee \, \bfb \, \vsg(\bs{i})^\inv$.
    Then:
    \begin{equation}
        \P\rnd{\calG_{\bs{i}}\rnd{{\WE + a N^{-1/2} \, \GUE}} \geq \bs{u}} - \P\rnd{\calG_{\bs{i}}\rnd{{\WE + a N^{-1/2} \, \WUE^*}} \geq \bs{u} - 5 \bs{\eta}}
        \leq N^{-1+\ee} \, \bfb^{-6},
    \end{equation}
    and the same holds if we switch the $\GUE$ and $\WUE^*$.
\end{lemma}

\begin{proof}
The lemmas of this section technically apply only to generalized Wigner ensembles, but since the Mehta-Pandey bulk ensemble is of the form $(1+o(1))\WE$, we may modify the lemmas to hold for this ensemble (rescaling test statistics appropriately) without changing the order of the error.
Set:
\begin{equation}
    \calJ = \prod_{a=1}^d \rnd{1 - \sum_{\abs{q} \leq \bfb^\inv} \calI_{i_a}\rnd{\b_{q, i_a} + \eta_a} \rnd{\calI_{i_a+1}\rnd{\b_{q-1, i_a}+u_a-\eta_a} - \calI_{i_a+1}\rnd{\b_{q, i_a}+u_a-\eta_a}}}
\end{equation}
Note the hidden list of parameters $\bs{\eta}_d = N^{-\ee} \, \bs{\eta}$.
Let $S = \WE + a N^{-1/2} \, \GUE$ and $T = \WE + a N^{-1/2} \, \WUE^*$.
By lemma \ref{lem: eigencount controls eigengaps} it suffices to show:
\begin{equation}
    \abs{\EE\sq{\calJ(S) - \calJ(T)}} \leq N^{-1+\ee} \, \bfb^{-6}.
\end{equation}
Let $Q^{(n)}$ and $\D^{(n)}(\xi)$ be as in definition \ref{def: lindenberg swap}, and notice:
\begin{equation}
    \abs{\EE\sq{\calJ(S) - \calJ(T)}}
    \leq \sum_{n=1}^{N(N+1)/2} \abs{\EE\sq{\calJ\rnd{Q^{(n)} + \D^{(n)}\rnd{S_{i_n, j_n}}} - \calJ\rnd{Q^{(n)} + \D^{(n)}\rnd{T_{i_n, j_n}}}}},
\end{equation}
by the triangle inequality.
Fix $n$, and let $\curx = a \, N^{-1/2} \, \GUE_{i_n, j_n}$, $\cury = a \, N^{-1/2} \, \WUE^*_{i_n, j_n}$, and $\curb = \WE_{i_n, j_n}$.
Taylor expand $\calJ(\xi) = \calJ(Q+\D(\xi))$ to third order about $\curb$:
\begin{align*}
    &\calJ\rnd{S_{i_n, j_n}} - \calJ\rnd{T_{i_n, j_n}} = \\
    &\sum_{k_1+k_2 \leq 2} \frac{1}{k_1! \, k_2!} \, \pp_{\Re \xi}^{k_1} \pp_{\Im \xi}^{k_2} \, \calJ\rnd{\curb} \, \rnd{\rnd{\Re \curx}^{k_1} \rnd{\Im \curx}^{k_2} - \rnd{\Re \cury}^{k_1} \rnd{\Im \cury}^{k_2}} + \\
    &\sum_{k_1 + k_2 = 3} \frac{1}{k_1! \, k_2!} \, \pp_{\Re \xi}^{k_1} \pp_{\Im \xi}^{k_2} \, \calJ\rnd{\xi_{k_1, k_2}^S} \, \rnd{\Re \curx}^{k_1} \rnd{\Im \curx}^{k_2} - \\
    &\sum_{k_1 + k_2 = 3} \frac{1}{k_1! \, k_2!} \, \pp_{\Re \xi}^{k_1} \pp_{\Im \xi}^{k_2} \, \calJ\rnd{\xi_{k_1, k_2}^T} \rnd{\Re \cury}^{k_1} \rnd{\Im \cury}^{k_2},
\end{align*}
where $\xi_{k_1, k_2}^S$ and $\xi_{k_1, k_2}^T$ are random variables with $\abs{\xi_{k_1, k_2}^S} \leq \abs{\curb} + \abs{\curx}$ and $\abs{\xi_{k_1, k_2}^T} \leq \abs{\curb} + \abs{\cury}$ (so that with overwhelming probability $\abs{\xi_{k_1, k_2}^S}, \abs{\xi_{k_1, k_2}^T} \leq N^{-1/2+\ee}$ and the lemmas of this section apply) furnished by the mean value form of Taylor's theorem.
We wish to control the expectation of this object.
Since $\curx$, $\cury$, and $Q + \D(\curb)$ are mutually independent, and $\GUE$ and $\WUE^*$ match to second order, the first sum has expectation zero.
By lemma \ref{lem: entry domination}, with overwhelming probability $\abs{\curx}, \abs{\cury} \leq N^{-1+\ee}$ (note the extra scaling factor of $N^{-1/2}$ compared to the usual generalized Wigner ensemble).
Thus it suffices to control:
\begin{equation}
    \pp^{k_1}_{\Re \xi} \pp^{k_2}_{\Im \xi} \, \calJ,
\end{equation}
for $k_1+k_2 = 3$.
Apply the product rule to $\calJ$.
Lemma \ref{lem: eigencount controls eigengaps} shows that in each resulting term, only the three differentiated factors of $\calJ$ are substantially larger than $1$.
Lemma \ref{lem: count statistic} shows that with overwhelming probability each of these factors is less than or equal to $N^\ee \, \bfb^{-k}$ times $\bfb^\inv$ (the number of terms in the relevant sum).
With overwhelming probability:
\begin{equation}
    \abs{\pp^{k_1}_{\Re \xi} \pp^{k_2}_{\Im \xi} \, \calJ}
    \leq N^\ee \, \bfb^{-6},
\end{equation}
and the result follows.
\end{proof}

\begin{lemma}[Edge CDF comparison]\label{lem: edge CDF comparison}
    Let $\bfb$ and $\bs{\eta}$ be as in lemma \ref{lem: gap CDF comparison}, with $\bs{i}$ at the left edge and $\abs{\bs{u}} \leq C\vsg(\bs{i})^\inv$. Then:
    \begin{align}
        \P\rnd{\rnd{\la_{\bs{i}}-\sg\gamma_{\bs{i}}}\rnd{{\WE + a N^{-1/6} \, \GUE}} \geq \bs{u}} - \P\rnd{\rnd{\la_{\bs{i}}-\sg\gamma_{\bs{i}}}\rnd{{\WE + a N^{-1/6} \, \WUE^*}} \geq \bs{u} - 2 \bs{\eta}} \\
        \leq N^{-1+\ee} \, \bfb^{-3}+N^{-\frac{1}{3}+\ee} \, \bfb^\inv,
    \end{align}
    and the same holds if we switch the $\GUE$ and $\WUE^*$.
\end{lemma}

\begin{proof}
Let $S=\sg^\inv\rnd{\WE + a N^{-1/6} \, \GUE}$, $T = \sg^\inv\rnd{\WE + a N^{-1/6} \, \WUE^*}$, and:
\begin{equation}
    \calJ = \prod_{a=1}^d \calI_{i_a}(\gamma_{i_a}+\sg^\inv\rnd{u_a-\eta_{i_a}}).
\end{equation}
Since $\calI_i^S(E) \approx \1_{\la_i^S > E}$ (see equation \ref{eq: I approx CDF}) and $\sg = 1 + o(1)$, it suffices to show:
\begin{equation}
    \abs{\EE\sq{\calJ(S) - \calJ(T)}} \leq N^{-1+\ee} \, \bfb^{-3} + N^{-1/3+\ee} \, \bfb^\inv.
\end{equation}
We Taylor expand as in the proof of lemma \ref{lem: gap CDF comparison} with $\curx = \sg^\inv a N^{-1/6} \, \GUE_{i_n, j_n}$ and $\cury = \sg^\inv a N^{-1/6} \, \WUE^*_{i_n, j_n}$.
We have a weaker moment matching estimate $\abs{\curx}, \abs{\cury} \leq N^{-2/3+\ee}$, but since each $\eta_{i_a}$ is of order $\bfb \, N^{-2/3+\ee}$ and each $\Im m_{\t{sc}}(\gamma_{i_a}+u_a-\eta_{i_a} + i \eta_d), \Im m_{\t{sc}}(-E_0+i\eta_d) = O(N^{-1/3+\ee})$, by lemma \ref{lem: count statistic}:
\begin{equation}
    \abs{\pp^{k_1}_{\Re \xi} \pp^{k_2}_{\Im \xi} \, \calJ}
    \leq N^{-1+\ee} \, \bfb^{-3} + N^{-1/3+\ee} \, \bfb^\inv,
\end{equation}
where the second term arises when all derivatives fall on the same instance of $\calI$.
The result follows.
\end{proof}

\begin{proofof}{Proposition \ref{prop: moment matching}}
Set $S = \WE+aN^{-1/2} \, \GUE$, $T = \WE+aN^{-1/2} \, \WUE^*$, and $F(\cdot)=F(\hat\calG_{\bs{i}}(\cdot))$.
For $A \subseteq [d]$ and $u \in \RR^d$, let $\pp_A = \prod_{j \in A} \pp_j$, $\bs{i}_A = \bs{i}|_A$, $\bs{u}_A = \bs{u}|_A$, and $\bs{u}^{A}_j = u_j \, \d_{j \in A}$.
We have:
\begin{equation}
    \EE\sq{F(S)} = \sum_{A \subseteq [d]} \int_{[0, \infty)^A} \pp_A F\rnd{\bs{u}^A} \; \P\rnd{\calG_{\bs{i}_A} \geq \frac{\bs{u}_A}{\vsg\rnd{\bs{i}_A}}} \, d\bs{u}_A,
\end{equation}
and similarly for $T$.
Let $F' = \pp_1 \cdots \pp_d F$.
It follows by lemma \ref{lem: gap CDF comparison} (since CDFs are nonincreasing) that:
\begin{align*}
    \abs{\EE\sq{F(S)-F(T)}}
    &\leq \sum_{A \subseteq [d]} \int_{[0, \infty)^A} \abs{\pp_A F} \abs{\P\rnd{\calG^S \geq \frac{\bs{u}_A}{\vsg\rnd{\bs{i}_A}}} - \P\rnd{\calG^T \geq \frac{\bs{u}_A}{\vsg\rnd{\bs{i}_A}}}} \, d\bs{u}_A \\
    &\leq \sum_{A \subseteq [d]} \int_{[0, \infty)^A} \abs{\pp_A F} \rnd{\P\rnd{\calG^S \geq \frac{\bs{u}_A-5N^\ee\bfb}{\vsg\rnd{\bs{i}_A}}} - \P\rnd{\calG^S \geq \frac{\bs{u}_A+5N^\ee\bfb}{\vsg\rnd{\bs{i}_A}}}} d\bs{u}_A \\
    &\phantom{\leq \sum_{A \subseteq [d]} \int_{[0, \infty)^A}} + (2L)^d \norm{F'}_\infty \, N^{-1+\ee} \, \bfb^{-6},
\end{align*}
where we used $\supp(F)\subseteq B_L(0)$ in the final line.
Now since each $\pp_A F$ is $C^1$ with the same bounded support, a change of variables yields:
\begin{equation}
    \abs{\EE\sq{F(S) - F(T)}}
    \leq \rnd{\norm{F'}_\infty \, N^{-1+\ee} \, \bfb^{-6} + C_d \, \abs{F'}_{C^{0, 1}} N^\ee \, \bfb} (2L)^d + C_d \, \norm{F'}_\infty N^\ee \, \bfb \, L^{d-1}.
\end{equation}
Taking $\bfb = N^{-1/7}$ reveals:
\begin{equation}
    \abs{\EE\sq{F(S) - F(T)}}
    \leq C_{L, d, F} \, N^{\ee-1/7},
\end{equation}
as desired.
\end{proofof}

\begin{proofof}{Proposition \ref{prop: edge matching}}
We proceed as in the proof of proposition \ref{prop: moment matching} with $S = \WE + a N^{-1/6} \, \GUE$, $T = \WE + a N^{-1/6} \, \WUE^*$, and $F(\cdot) = F(\hat\la_{\bs{i}}(\cdot))$, using one integral over $(-\infty, \infty)^d$ instead of a sum of integrals over $[0, \infty)^A$.
We use lemma \ref{lem: edge CDF comparison} in place of lemma \ref{lem: gap CDF comparison}, and obtain:
\begin{equation}
    \abs{\EE\sq{F(S) - F(T)}}
    \leq C_{L, d, F} \rnd{\norm{F'}_\infty \, \rnd{N^{-1+\ee} \, \bfb^{-3} + N^{-\frac{1}{3}+\ee} \, \bfb^\inv} + C_{d, F} \, N^{\ee} \, \bfb + N^\ee \, \bfb}.
\end{equation}
Taking $\bfb = N^{-1/6}$ establishes the desired result.
\end{proofof}
\section{Removing the Gaussian divisible component}
\label{sec:remove-gde}

At last, we show:
\begin{equation}
    \GDE_{t_0} + \sqrt{s} \, \WUE^* \approx \WOE + \sqrt{s} \, \WUE^*
\end{equation}
for some choice of $\GDE_{t_0}$ via approximation and moment matching.
Our argument generalizes to the case where $\WUE^*$ is replaced by $\WE$, so we will state our results in this generality.
We first recall a classical lemma:

\begin{lemma}[Four-moment law \cite{TaVu11}*{Lemma 28}]\label{lem: four moment law}
    Let $\nu_2, \nu_3, \nu_4 \in \R$ with $\nu_2, \nu_4 > 0$ such that:
    \begin{equation}
        \nu_4 \nu_2 - \nu_3^2 \geq \nu_2^3.
    \end{equation}
    Then there exists a bounded random variable $\curb_0$ whose first four moments are $0$, $\nu_2$, $\nu_3$, and $\nu_4$ (respectively).
\end{lemma}

\begin{corollary}[Approximation by a Gaussian divisible distribution] \label{cor: approximation}
    Let $C_0 > 0$ and suppose $\mu_2, \mu_3, \mu_4 \in \R$ with $C_0^\inv < \mu_2, \mu_4 < C_0$, $\abs{\mu_3} \leq C_0$, and $\mu_4 \mu_2 - \mu_3^2 \geq \mu_2^3$.
    Let $\curg \sim \calN(0, 1)$.
    Then there exist $\hat c, \hat C>0$ depending only on $C_0$ such that for $t \leq \hat c$, there exists a bounded random variable $\curb_0 = \curb_{0, t}$ so that:
    \begin{equation}
        \curb := e^{-t/2} \curb_0 + \rnd{1-e^{-t}}^{1/2} \, \curg
    \end{equation}
    has first three moments equal to $0$, $\mu_2$, and $\mu_3$, respectively, and:
    \begin{equation}
        \abs{\EE\sq{\curb^4} - \mu_4} \leq \hat C t.
    \end{equation}
\end{corollary} 

\begin{proof}
We will use lemma \ref{lem: four moment law} to construct $\curb_0$.
Let $\nu_2 = e^t \, \mu_2 - e^t + 1$ and $\nu_3 = e^{3t/2} \, \mu_3$, so that $e^{-t} \, \nu_2 + \rnd{1-e^{-t}} = \mu_2$ and $e^{-3t/2} \, \nu_3 = \mu_3$.
Notice for $t$ sufficiently small, $\abs{\nu_2 - \mu_2}, \abs{\nu_3 - \mu_3} \leq \hat C t$.
It follows that for $t$ much smaller than $C_0^\inv$:
\begin{equation}
    \mu_4 \, \nu_2 - \nu_3^2 - \nu_2^3 \geq -\hat C t.
\end{equation}
Thus there exists $\nu_4 > \mu_4$ such that $\nu_4 \nu_2 - \nu_3^2 \geq \nu_2^3$ and $\abs{\nu_4 - \mu_4} \leq \hat C t$.
Therefore, for some $\hat c > 0$ depending only on $C_0$, for $t \leq \hat c$, we may construct a real random variable $\curb_0$ (independent of $\curg$) such that $\curb := e^{-t/2} \curb_0 + \rnd{1-e^{-t}}^{1/2} \, \curg$ has first three moments equal to $0$, $\mu_2$, and $\mu_3$, respectively, and such that:
\begin{align}
    \abs{\EE\sq{\curb^4}-\mu_4}
    &= \abs{e^{-2t} \, \nu_4 + 6e^{-t} \, (1-e^{-t}) \, \nu_2 + 3\rnd{1-e^{-t}}^2 - \mu_4} \\
    &\leq \nu_4 \, \abs{e^{-2t}-1} + \abs{\nu_4-\mu_4} + 6 \, \nu_2 \, e^{-t} \, \abs{1-e^{-t}} + 3 \, \abs{1-e^{-t}}^2 
    \leq C t,
\end{align}
as desired.
\end{proof}

\begin{definition}[Gaussian divisible approximation] \label{def: gaussian divisible approximation}
    Let $0 < t_0 < N^{-\ee}$.
    Given a $\WOE$, we may use corollary \ref{cor: approximation} to construct a $\GDE_{t_0}$ such that the first three moments of each entry $\GDE_{i, j}$ match the corresponding moments of $\WOE_{i, j}$ and:
    \begin{equation}
        N^2 \, \abs{\EE\sq{\GDE_{i, j}^4} - \EE\sq{\WOE_{i, j}^4}} \leq \hat C t_0.
    \end{equation}
    We call $\GDE_{t_0}$ a Gaussian divisible approximation of $\WOE$, and write $\GDE_{t_0} \sim \WOE$.
\end{definition}

We are now ready to state the main results of this section.
Since our ensembles have scale $\sg_s = \rnd{1+s}^{1/2}$, we use the normalization $\hat \la_{i, s} = \vsg(i) \rnd{\la_i-\sg_s \gamma_i}$ to present our findings at the edge.

\begin{proposition}[Bulk approximation] \label{prop: egap approximation}
    Let $F \colon \R^d \rightarrow \R$ be supported on $B_L(0)$ and suppose $\pp_1 \cdots \pp_d \, F$ is $C^1$.
    Suppose furthermore that $0 \leq t_0 \leq N^{-\ee}$.
    Then there exists a constant $C_{L, d, F}$ dependent on $L$, $d$ and $\norm{\pp_1 \cdots \pp_d \, F}_{C^1}$ such that for $\bs{i} \in [\![1, N-1]\!]^d$ and any $s = o(1)$:
    \begin{equation}
        \abs{\EE\sq{F\rnd{\hat\calG_{\bs{i}}\rnd{\GDE_{t_0}+\sqrt{s} \, \WE}} - F\rnd{\hat\calG_{\bs{i}}\rnd{\WOE+\sqrt{s} \, \WE}}}}
        \leq C_{L, d, F} \, \rnd{N^{\ee + 4/11} \, t_0 + N^{\ee - 1/22}},
    \end{equation}
    provided $\GDE_{t_0} \sim \WOE$.
\end{proposition}

\begin{proposition}[Edge approximation]\label{prop: edge approximation}
    Let $F$, $C$, and $s$ be as in proposition \ref{prop: egap approximation}, with $\bs{i}$ at the edge and $N^{-1/3} \leq t_0 \leq N^{-\ee}$.
    Let $\sg_s = (1+s)^{1/2}$ and $\hat \la_{\bs{i}} = \vsg(i) \rnd{\la_{\bs{i}}-\sg_s \gamma_{\bs{i}}}$.
    Then:
    \begin{equation}
        \abs{\EE\sq{F\rnd{\hat\la_{\bs{i}, s}\rnd{\GDE_{t_0}+\sqrt{s} \, \WE}} - F\rnd{\hat\la_{\bs{i}, s}\rnd{\WOE+\sqrt{s} \, \WE}}}}
        \leq C_{L, d, F} \, N^{\ee-1/6} \, t_0^{1/2},
    \end{equation}
    provided $\GDE_{t_0} \sim \WOE$.
\end{proposition}

As in section \ref{sec:Moment matching}, we first compare CDFs via Lindeberg swapping:

\begin{lemma}[Gap CDF approximation]\label{lem: CDF approximation}
    Let $0 < \bfb < N^{-\ee}$ and $0 \leq t_0 \leq N^{-\ee}$.
    Consider $\bs{i} \in [\![ 1, N-1 ]\!]^d$ and $0 \leq \bs{u} \leq C\vsg(\bs{i})^\inv$.
    Set $\bs{\eta} = N^{\ee} \, \vsg(\bs{i})^\inv \, \bfb$.
    Then for $s = o(1)$ and $\GDE_{t_0} \sim \WOE$:
    \begin{equation*}
        \P\rnd{\calG_{\bs{i}}\rnd{{\GDE_{t_0} + \sqrt{s} \, \WE}} \geq \bs{u}} - \P\rnd{\calG_{\bs{i}}\rnd{{\WOE + \sqrt{s} \, \WE}} \geq \bs{u} - 5 \bs{\eta}}
        \leq N^{\ee} \, t_0 \, \bfb^{-8} + N^{-\half+\ee} \, \bfb^{-10},
    \end{equation*}
    and the same holds if we switch $\GDE_{t_0}$ and $\WOE$.
\end{lemma}

\begin{proof}
We proceed as in the proof of lemma \ref{lem: gap CDF comparison}, except we let $\cura = \rnd{\GDE_{t_0}}_{i_n, j_n}$, $\curb = \WOE_{i_n, j_n}$, and $\curx = \rnd{s^{1/2} \, \WE}_{i_n, j_n}$, then Taylor expand $\calJ$ to fifth order about $\curx$:
\begin{align}
    \calJ\rnd{\cura+\curx} - \calJ\rnd{\curb+\curx}
    &= \sum_{k \leq 3} \frac{1}{k!} \, \calJ^{(k)}\rnd{\curx} \, \rnd{\cura^k-\curb^k} +
    \frac{1}{24} \, \calJ^{(4)}\rnd{\curx} \, \rnd{\cura^4-\curb^4} \\
    &\phantom{=} \; \; \, + \frac{1}{120} \, \rnd{\calJ^{(5)}\rnd{\xi^S} \, \cura^5 - \calJ^{(5)}\rnd{\xi^T} \, \curb^5},
\end{align}
where $\xi^S$ and $\xi^T$ are random variables satisfying $\abs{\xi^S}, \abs{\xi^T} \leq N^{-1/2+\ee}$ with overwhelming probability, furnished by the mean value form of Taylor's theorem.
When we take the expectation of the above expression, the first sum disappears, the fourth derivative term is controlled by $N^{-2+\ee} \, t_0 \, \bfb^{-8}$, and the final term is controlled by $N^{-5/2+\ee} \, \bfb^{-10}$.
The result follows as desired.
\end{proof}

\begin{lemma}[Edge CDF approximation]\label{lem: edge CDF approximation}
    Let $\bfb$ and $\bs{\eta}$ be as in lemma \ref{lem: CDF approximation} with $\bs{i}$ at the left edge, $\abs{\bs{u}} \leq C\vsg(\bs{i})^\inv$, and $N^{-1/3} \leq t_0 \leq N^{-\ee}$.
    Then for $s = o(1)$ and $\GDE_{t_0} \sim \WOE$:
    \begin{align*}
        \P\rnd{\rnd{\la_{\bs{i}}-\sg_s\gamma_{\bs{i}}}\rnd{{\GDE_{t_0} + \sqrt{s} \, \WE}} \geq \bs{u}} - \P\rnd{\rnd{\la_{\bs{i}}-\sg_s\gamma_{\bs{i}}}\rnd{{\WOE + \sqrt{s} \, \WE}} \geq \bs{u} - 5 \bs{\eta}} \\
        \leq N^{-4/3+\ee} \, t_0 \, \bfb^{-4} + N^{-1/3+\ee} \, t_0 \, \bfb^\inv  \\
        + N^{-13/6+\ee} \, \bfb^{-5} + N^{-5/6+\ee} \, \bfb^\inv,
    \end{align*}
    and the same holds if we switch $\GDE_{t_0}$ and $\WOE$.
\end{lemma}

\begin{proof}
We modify the proof of lemma \ref{lem: CDF approximation} in the same way we modified the proof of lemma \ref{lem: gap CDF comparison} to obtain lemma \ref{lem: edge CDF comparison}.
Since the scale of our ensembles now depends on $s$, we use $\sg_s = (1+s)^{1/2}$ in place of $\sg$.
The fourth derivative term is controlled by $N^{-2+\ee} \, t_0 \, \rnd{N^{-4/3} \, \bfb^{-4}+N^{-1/3} \, \bfb^\inv}$, and the remainder term is controlled by $N^{-5/2+\ee}\rnd{N^{-5/3} \, \bfb^{-5} + N^{-1/3} \, \bfb^\inv}$.
The result follows.
\end{proof}

\begin{proofof}{Proposition \ref{prop: egap approximation}}
We proceed as in the proof of proposition \ref{prop: moment matching}, but lemma \ref{lem: CDF approximation} gives us new error terms.
Recall $F' = \pp_1 \cdots \pp_d F$.
Set $S = \GDE_{t_0}+\sqrt{s} \, \WE$, $T = \WOE+\sqrt{s} \, \WE$, and $F(\cdot)=F(\hat\calG_{\bs{i}}(\cdot))$.
Then:
\begin{align*}
    \abs{\EE\sq{F(S) - F(T)}}
    &\leq \rnd{\norm{F'}_\infty \, N^{\ee} \, t_0 \, \bfb^{-8} + \norm{F'}_\infty \, N^{-\half+\ee} \, \bfb^{-10}  + C_d \, \abs{F'}_{C^{0, 1}} N^{\ee} \, \bfb} L^d \\
    &\phantom{\leq} + C_d \, \norm{F'}_\infty N^\ee \, \bfb \, L^{d-1}.
\end{align*}
Taking $\bfb = N^{-1/22}$ yields the desired result.
\end{proofof}

\begin{proofof}{Proposition \ref{prop: edge approximation}}
We follow the proof of proposition \ref{prop: egap approximation} with $F(\cdot) = F(\hat\la_{\bs{i}}(\cdot))$, using one integral over $(-\infty, \infty)^d$ instead of a sum of integrals over $[0, \infty)^A$, and applying lemma \ref{lem: edge CDF approximation} in place of lemma \ref{lem: CDF approximation}:
\begin{align*}
    \abs{\EE\sq{F(S) - F(T)}}
    &\leq \Big(\norm{F'}_\infty \, N^{-4/3+\ee} \, t_0 \, \bfb^{-4}
    + \norm{F'}_\infty \, N^{-1/3+\ee} \, t_0 \, \bfb^\inv \\
    &\phantom{\leq} \; + \norm{F'}_\infty N^{-13/6+\ee} \, \bfb^{-5}
    + \norm{F'}_\infty N^{-5/6+\ee} \, \bfb^\inv
    + C_d \, \abs{F'}_{C^{0, 1}} N^{\ee} \, \bfb\Big) L^d \\
    &\phantom{\leq} \; + C_d \, \norm{F'}_\infty N^\ee \, \bfb \, L^{d-1}.
\end{align*}
Taking $\bfb = N^{-1/6} \, t_0^{1/2}$ (and recalling that $t_0 \geq N^{-1/3}$) completes the proof.
\end{proofof}

\section{Proof of main results}
\label{sec: proof of main results}

\begin{proofof}{Theorem \ref{thm: gap comparison}}
Let $F(\cdot)=F(\hat\calG_{\bs{i}}(\cdot))$.
By proposition \ref{prop: dynamics}, since $\bs{i}$ lives in the bulk and $F$ is necessarily Lipschitz on $\R^d$, there exists a constant $C_{L, d, F} > 0$ depending on $L$, $d$, and $\abs{F}_{C^{0, 1}}$ such that:
\begin{equation}
    \abs{\EE\sq{F\rnd{\GOE + a N^{-1/2} \, \GUE} - F\rnd{\GDE_{t_0} + aN^{-1/2} \, \GUE}}}
    \leq C_{L, d, F} \, N^{\ee-1} \, t_0^\inv,
\end{equation}
where the $\GDE_{t_0}$ approximates the $\WOE$ in our theorem in the sense of definition \ref{def: gaussian divisible approximation}.
By proposition \ref{prop: moment matching}:
\begin{equation}
    \abs{\EE\sq{F\rnd{\GDE_{t_0} + aN^{-1/2} \, \GUE} - F\rnd{\GDE_{t_0} + aN^{-1/2} \, \WUE^*}}}
    \leq C_{L, d, F} \, N^{\ee-1/7}.
\end{equation}
Finally, by proposition \ref{prop: egap approximation}:
\begin{equation}
    \abs{\EE\sq{F\rnd{\GDE_{t_0} + aN^{-1/2} \, \WUE^*} - F\rnd{\WOE + aN^{-1/2} \, \WUE^*}}}
    \leq C_{L, d, F} \, \rnd{N^{\ee + 4/11} \, t_0 + N^{\ee - 1/22}}.
\end{equation}
Take $t_0 = N^{-15/22}$ and apply the triangle inequality to obtain:
\begin{equation}
    \abs{\EE\sq{F\rnd{\GOE + a N^{-1/2} \, \GUE} - F\rnd{\WOE + aN^{-1/2} \, \WUE^*}}}
    \leq \hat C_{L, d, F} \, N^{\ee-1/22},
\end{equation}
as desired.
\end{proofof}

\begin{proofof}{Theorem \ref{thm: edge comparison}}
We proceed as in the proof of theorem \ref{thm: gap comparison} with $F(\cdot) = F(\hat\la_{\bs{i}}(\cdot))$.
By proposition \ref{prop: dynamics}:
\begin{equation}
    \abs{\EE\sq{F\rnd{\GOE + a N^{-1/6} \, \GUE} - F\rnd{\GDE_{t_0} + aN^{-1/6} \, \GUE}}}
    \leq C_{L, d, F} \, N^{\ee-1/3} \, t_0^\inv.
\end{equation}
By proposition \ref{prop: edge matching}:
\begin{equation}
    \abs{\EE\sq{F\rnd{\GDE_{t_0} + aN^{-1/6} \, \GUE} - F\rnd{\GDE_{t_0} + aN^{-1/6} \, \WUE^*}}}
    \leq C_{L, d, F} \, N^{\ee-1/6}.
\end{equation}
Finally, by proposition \ref{prop: edge approximation}:
\begin{equation}
    \abs{\EE\sq{F\rnd{\GDE_{t_0} + aN^{-1/6} \, \WUE^*} - F\rnd{\WOE + aN^{-1/6} \, \WUE^*}}}
    \leq C_{L, d, F} \, N^{\ee-1/6} \, t_0^{1/2}.
\end{equation}
Taking $t_0 = N^{-1/9} > N^{-1/3}$ gives:
\begin{equation}
    \abs{\EE\sq{F\rnd{\GOE + a N^{-1/6} \, \GUE} - F\rnd{\WOE + aN^{-1/6} \, \WUE^*}}}
    \leq \hat C_{L, d, F} \, N^{\ee-1/6},
\end{equation}
as desired.
\end{proofof}

\section*{Acknowledgements}

The authors thank Paul Bourgade for suggesting the problem and providing support throughout the research process.

\,

\textbf{AI Disclosure.} The authors developed these mathematical results and wrote the initial draft without help from AI.
ChatGPT was used afterwards to identify small mathematical and grammatical errors and recommend revisions.
The authors would be delighted to discuss any part of the proof and/or answer any questions you may have over coffee or email upon request.

\end{document}